\documentclass[a4paper,11pt]{article}
\usepackage[english]{babel}
\usepackage{amssymb,amsmath,amsthm}
\usepackage{enumerate,enumitem}
\usepackage{tikz,graphicx,color}
\usepackage{epsfig}
\usepackage{subcaption}
\usepackage{xcolor}
\usepackage{hyperref}
\usepackage[nameinlink]{cleveref}
\usepackage[hmargin=2.1cm,vmargin=2cm]{geometry}
\usepackage{authblk}
\usetikzlibrary{decorations.pathmorphing}
\usepackage[titletoc]{appendix}

\usepackage[square,sort,comma,numbers]{natbib}
\theoremstyle{plain}
\newtheorem{thm}{Thm}[section]

\newtheorem{claim}{Claim}
\newtheorem{theorem}[thm]{Theorem}
\newtheorem{lemma}[thm]{Lemma}
\newtheorem{corollary}[thm]{Corollary}
\newtheorem{proposition}[thm]{Proposition}

\newtheorem{problem}[thm]{Problem}

\newtheorem{observation}[thm]{Observation}
\newtheorem{definition}[thm]{Definition}

\usepackage{mathtools,booktabs,array,needspace}
\newcommand{\Z}{\mathbb Z}
\newcommand{\F}{\mathcal F}
\newcommand{\Fc}{\mathcal F_0}
\newcommand{\Prism}{\widehat{T}}
\newcommand{\Pet}{\widehat{P}}
\newcommand{\Cube}{\widehat{Q}}
\newcommand{\Kfourstar}{K_4^\circ}
\newcommand{\Dia}{\widehat{D}}
\newcommand{\Gthree}{\widehat{W}}
\newcommand{\dist}{d_{[6]}}
\numberwithin{equation}{section}
\crefname{thm}{theorem}{theorems}
\Crefname{thm}{Theorem}{Theorems}
\newenvironment{proof*}{\noindent \emph{Proof of the claim.}}{\hfill$\Diamond$}

\title{\LARGE Brooks' theorem for signed subcubic graphs}
\author{Chenxing Li}
\author{Zhouningxin Wang}
\date{}
	
\affil{\small School of Mathematical Sciences and LPMC, Nankai University, Tianjin 300071, China \linebreak Emails: chenxingli@mail.nankai.edu.cn; wangzhou@nankai.edu.cn}

\begin{document}
\maketitle

\begin{abstract}
We establish a Brooks-type theorem for signed subcubic graphs under the notion of circular chromatic numbers. Up to switching isomorphism, there are exactly seven simple subcubic signed graphs that are critical for circular \(3\)-colorability. Consequently, a simple signed subcubic graph has circular chromatic number at most \(3\) if and only if it contains none of these seven signed graphs as a subgraph. 
\end{abstract}

\section{Introduction}\label{sec:intro}
Brooks' theorem~\cite{Brooks1941} is a cornerstone of graph coloring: every connected graph $G$ of maximum degree $\Delta$ satisfies $\chi(G)\leq\Delta$, unless $G$ is a complete graph or an odd cycle. In particular, when $\Delta=3$, every connected subcubic graph other than $K_4$ is $3$-colorable. Gallai~\cite{Gallai1963} strengthened the critical-graph perspective by proving that, in a $k$-critical graph, every block of the subgraph induced by the vertices
of degree $k-1$ is a complete graph or an odd cycle.

Brooks' theorem has motivated several extensions to other coloring problems and more general classes of graphs.
The Brooks bound extends to list coloring, independently by Vizing~\cite{Vizing1976} and by Erd\H{o}s, Rubin, and Taylor~\cite{ERT1980}. A stronger degree-list characterization, due to Borodin~\cite{Borodin1977} and independently to Erd\H{o}s, Rubin, and Taylor~\cite{ERT1980}, states that a connected graph is degree-choosable precisely when it is not a Gallai tree, that is, when not every block is a complete graph or an odd cycle. For the notion of DP-colorings, the analogous obstruction permits cycles of either parity as blocks~\cite{BKP2017}. Brooks-type bounds have also been developed for signed graphs. M\'a\v{c}ajov\'a, Raspaud, and \v{S}koviera~\cite{MRS2016} proved that the signed chromatic number $\chi_{\pm}(G,\sigma)$ of a connected simple signed graph is at most $\Delta(G)$, unless the graph is a balanced complete graph, a balanced odd cycle, or an unbalanced even cycle. In this paper, we extend it to signed graphs under the notion of circular colorings introduced by Naserasr, Wang and Zhu in~\cite{NWZ2021}.

A \emph{signed graph} $(G,\sigma)$ consists of an underlying graph $G=(V,E)$ and a \emph{signature} $\sigma:E(G)\to\{+1,-1\}$. An edge is called \emph{positive} or \emph{negative} according to its sign. When the signature is clear from the context, we also denote a signed graph by $\widehat{G}$. For a signed graph $\widehat{G}$ and a vertex $v\in V(\widehat{G})$, \emph{switching} at $v$ means reversing the signs of all edges incident with $v$. Two signatures of the same underlying graph $G$ are \emph{switching equivalent} if one can be obtained from the other by a sequence of switchings. Two signed graphs are \emph{switching isomorphic} if there exists an isomorphism between their underlying graphs under which their signatures are switching equivalent. 

The \emph{sign} of a path or a cycle is the product of the signs of its edges. A path or a cycle is \emph{positive} or \emph{negative} according to its sign. Zaslavsky~\cite{Zaslavsky1982} proved that two signatures of the same graph are switching equivalent if and only if every cycle has the same sign under both signatures. In particular, a signed graph is switching equivalent to an all-positive signed graph if and only if it contains no negative cycle.

Let $\Z_k=\{0,1,\ldots,k-1\}$. For any two elements $a,b\in \Z_k$, the \emph{circular distance} between $a$ and $b$ in $\Z_k$, denoted by $d_{[k]}(a,b)$, is defined to be $d_{[k]}(a,b):=\min\{|a-b|,k-|a-b|\}$.

\begin{definition}{\rm \cite{NWZ2021}}
For any positive integers $p,q$ such that $p\geq 2q$ and $p$ is even, a \emph{circular $\frac pq$-coloring} of a signed graph $\widehat{G}$ is a mapping $\varphi:V(\widehat{G})\to \Z_p$ such that
\begin{itemize}
\itemsep 0em
    \item for each positive edge $uv$, $d_{[p]}(\varphi(u),\varphi(v))\geq q$;
    \item for each negative edge $uv$, $d_{[p]}(\varphi(u),\varphi(v))\leq \frac p2-q$.
\end{itemize}
The \emph{circular chromatic number} $\chi_c(\widehat{G})$ is the infimum of all values $\frac pq$ for which $\widehat{G}$ admits a circular $\frac pq$-coloring.
\end{definition}

In particular, a circular $3$-coloring of a signed graph $\widehat{G}$ is a mapping $\varphi:V(\widehat{G})\to \Z_6$ such that $\dist(\varphi(u),\varphi(v))\geq 2$ for each positive edge $uv$, and $\dist(\varphi(u),\varphi(v))\leq 1$ for each negative edge $uv$. All additions of colors in a circular $3$-coloring are taken modulo $6$. A graph is \emph{$3$-critical} if it admits no circular $3$-coloring, but deleting any edge or vertex results in a signed graph that is circular $3$-colorable. Two colors in $\Z_6$ are \emph{antipodal} if their circular distance is exactly $3$. Note that the circular $3$-colorability is invariant under switching. If $\widehat{G}'$ is obtained from $\widehat{G}$ by switching at a vertex $v$, then any circular $3$-coloring $\varphi$ of $\widehat{G}$ induces a circular $3$-coloring $\varphi'$ of $\widehat{G}'$ by setting $\varphi'(v)=\varphi(v)+3$ and $\varphi'(u)=\varphi(u)$ for every $u\in V(\widehat{G})\setminus \{v\}$. It is easy to see that a digon (that is, two parallel edges of the same endpoints with one positive and one negative) has circular chromatic number $4$. Hence, throughout the paper, all graphs considered are finite and simple.

Several results on the circular $3$-colorability of signed graphs have been established. Beaudou, Haxell, Nurse, Sen, and Wang~\cite{BHNSW2024} studied the density of circular $3$-critical signed graphs and proved that every such graph on $n$ vertices has at least $\frac{3n-1}{2}$ edges. For signed planar graphs, Li, Li, and Wang~\cite{LLW2025} proved that every signed planar graph without cycles of length from $4$ to $9$ and without intersecting triangles admits a circular $3$-coloring.  Naserasr and Zhou~\cite{NZ2025} recently proved that every signed
subcubic graph $(G,\sigma)$ with no component switching-isomorphic to
$(K_4,+)$ satisfies $\chi_c(G,\sigma)\leq \frac{10}{3}$. We strengthen this result by characterizing the signed subcubic graphs for which $\chi_c(G,\sigma)>3$.

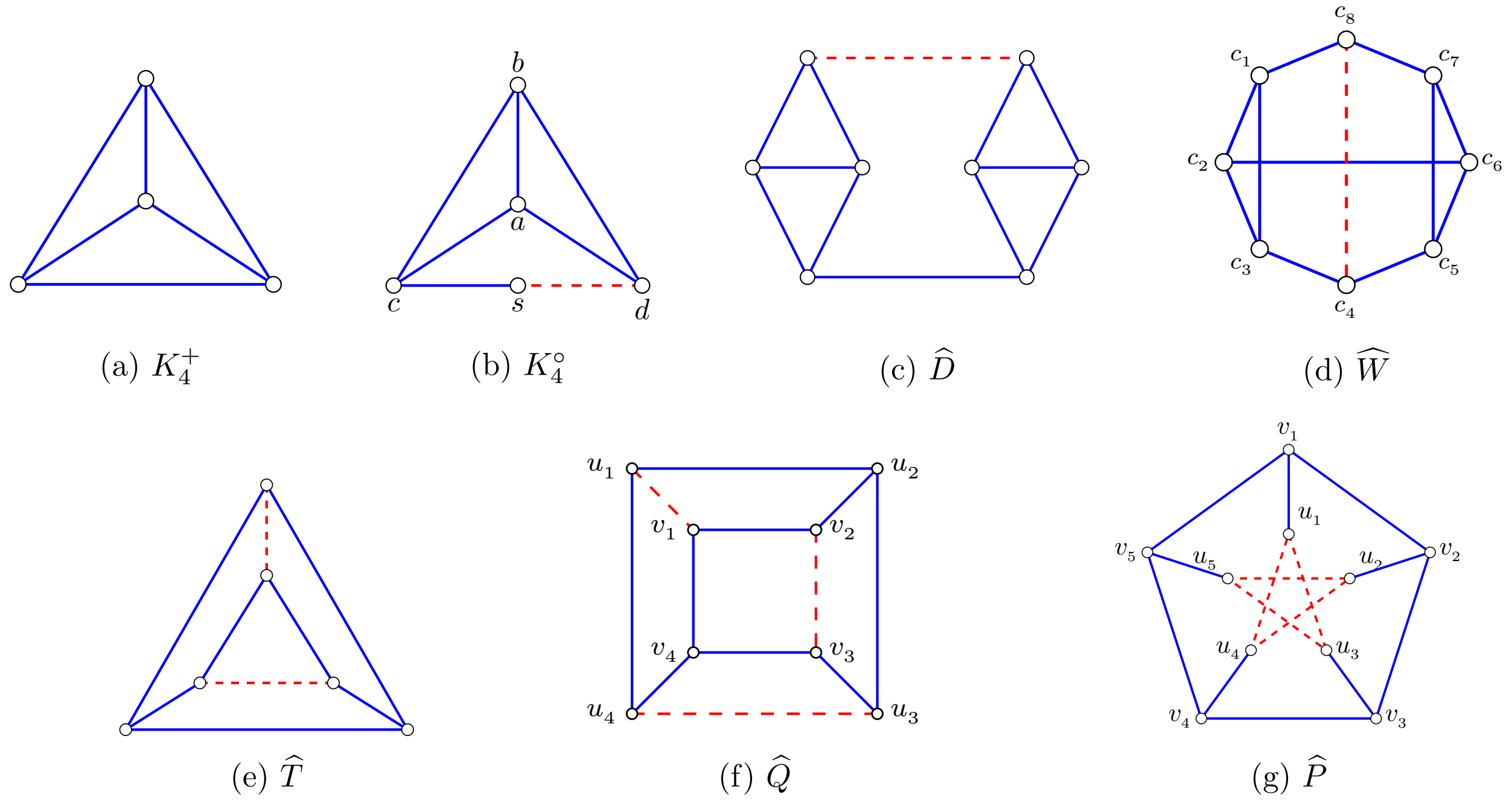
\begin{figure}[htbp]
\centering

\tikzset{
    sgpos/.style={draw=blue, line width=0.8pt},
    sgpos1/.style={draw=blue, line width=1pt},
    sgneg/.style={draw=red, dashed, line width=0.8pt},
    sgneg1/.style={draw=red, dashed, line width=1pt},
    sgv/.style={
        circle,
        draw=black,
        fill=white,
        inner sep=0pt,
        minimum size=4.5pt
    },
    sglabel/.style={
        circle,
        draw=black,
        fill=white,
        inner sep=0.5pt,
        font=\scriptsize
    }
}

\begin{subfigure}[t]{0.2\textwidth}
\centering
\resizebox{\linewidth}{!}{
\begin{tikzpicture}
    \coordinate (A) at (0,0);
    \coordinate (B) at (2.6,0);
    \coordinate (C) at (1.3,2.1);
    \coordinate (D) at (1.3,0.85);
    \node[scale=0.8, below=1pt,color=white]  at (B) {$d$};

    \draw[sgpos] (A)--(B)--(C)--cycle;
    \draw[sgpos] (D)--(A);
    \draw[sgpos] (D)--(B);
    \draw[sgpos] (D)--(C);

    \foreach \p in {A,B,C,D}
        \node[sgv] at (\p) {};
\end{tikzpicture}
}
\caption{$K_4^+$}
\end{subfigure}
\hfill
\begin{subfigure}[t]{0.2\textwidth}
\centering
\resizebox{\linewidth}{!}{
\begin{tikzpicture}
    \coordinate (A) at (1.3,0.85);
    \coordinate (B) at (1.3,2.1);
    \coordinate (C) at (0,0);
    \coordinate (D) at (2.6,0);
    \coordinate (s) at (1.3,0);

    \node[scale=0.8,below=1pt]  at (A) {$a$};
    \node[scale=0.8,above=1pt]  at (B) {$b$};
    \node[scale=0.8,below=1pt]  at (C) {$c$};
    \node[scale=0.8,below=1pt]  at (D) {$d$};
    \node[scale=0.8,below=1pt]  at (s) {$s$};

    \draw[sgpos] (A)--(B);
    \draw[sgpos] (A)--(C);
    \draw[sgpos] (B)--(C);
    \draw[sgpos] (A)--(D);
    \draw[sgpos] (B)--(D);
    \draw[sgpos] (C)--(s);
    \draw[sgneg] (D)--(s);

    \foreach \p in {A,B,C,D,s}
        \node[sgv] at (\p) {};
\end{tikzpicture}
}
\caption{$\Kfourstar$}
\end{subfigure}
\hfill
\begin{subfigure}[t]{0.24\textwidth}
\centering
\resizebox{\linewidth}{!}{
\begin{tikzpicture}
    \coordinate (T1) at (0,1.2);
    \coordinate (L1) at (-0.6,0);
    \coordinate (R1) at (0.6,0);
    \coordinate (B1) at (0,-1.2);

    \coordinate (T2) at (2.4,1.2);
    \coordinate (L2) at (1.8,0);
    \coordinate (R2) at (3.0,0);
    \coordinate (B2) at (2.4,-1.2);

    \node[below=1pt,color=white]  at (B2) {$d$};

    \draw[sgpos] (T1)--(L1)--(B1)--(R1)--(T1);
    \draw[sgpos] (L1)--(R1);

    \draw[sgpos] (T2)--(L2)--(B2)--(R2)--(T2);
    \draw[sgpos] (L2)--(R2);

    \draw[sgneg] (T1)--(T2);
    \draw[sgpos] (B1)--(B2);

    \foreach \p in {T1,L1,R1,B1,T2,L2,R2,B2}
        \node[sgv] at (\p) {};
\end{tikzpicture}
}
\caption{$\Dia$}
\end{subfigure}
\hfill
\begin{subfigure}[t]{0.24\textwidth}
\centering
\resizebox{\linewidth}{!}{
\begin{tikzpicture}
    \def\r{1.15}
    \def\rlab{1.38}

    \begin{scope}[shift={(0.9,0)}]

    \foreach \i/\ang in {
        1/135, 8/90, 7/45, 6/0,
        5/315, 4/270, 3/225, 2/180
    }{
        \coordinate (c\i) at (\ang:\r);
    }

    \draw[sgpos]
        (c1)--(c8)--(c7)--(c6)--(c5)--(c4)--(c3)--(c2)--cycle;

    \draw[sgpos] (c1)--(c3);
    \draw[sgpos] (c2)--(c6);
    \draw[sgpos] (c5)--(c7);
    \draw[sgneg] (c8)--(c4);

    \foreach \i/\ang in {
        1/135, 8/90, 7/45, 6/0,
        5/315, 4/270, 3/225, 2/180
    }{
        \node[sgv] at (c\i) {};
        \node[scale=0.8,font=\scriptsize] at (\ang:\rlab) {$c_{_{\i}}$};
    }

    \end{scope}
\end{tikzpicture}
}
\caption{$\Gthree$}
\end{subfigure}

\par\medskip


\hfill
\begin{subfigure}[t]{0.24\textwidth}
\centering
\resizebox{!}{0.7\textwidth}{
\begin{tikzpicture}
    \coordinate (A) at (0,2.2);
    \coordinate (B) at (-1.9,-1.1);
    \coordinate (C) at (1.9,-1.1);

    \coordinate (a) at (0,0.98);
    \coordinate (b) at (-0.9,-0.47);
    \coordinate (c) at (0.9,-0.47);

    \draw[sgpos1] (A)--(B)--(C)--cycle;

    \draw[sgpos1] (a)--(b);
    \draw[sgneg1] (b)--(c);
    \draw[sgpos1] (c)--(a);

    \draw[sgneg1] (A)--(a);
    \draw[sgpos1] (B)--(b);
    \draw[sgpos1] (C)--(c);

    \foreach \p in {A,B,C,a,b,c}
        \node[sgv] at (\p) {};
\end{tikzpicture}
}
\caption{$\Prism$}
\end{subfigure}
\hfill
\begin{subfigure}[t]{0.27\textwidth}
\centering
\resizebox{!}{0.7\textwidth}{
\begin{tikzpicture}[
    sgpos/.style={draw=blue, line width=0.6pt},
    sgneg/.style={draw=red, dashed, line width=0.6pt},
    sgv/.style={
        circle,
        draw=black,
        fill=white,
        inner sep=0pt,
        minimum size=2.5pt
    }
]
    \coordinate (A) at (0,2);
    \coordinate (B) at (2,2);
    \coordinate (C) at (2,0);
    \coordinate (D) at (0,0);

    \coordinate (a) at (0.5,1.5);
    \coordinate (b) at (1.5,1.5);
    \coordinate (c) at (1.5,0.5);
    \coordinate (d) at (0.5,0.5);

    \node[scale=0.8,font=\scriptsize,left=0pt]  at (A) {$u_{_1}$};
    \node[scale=0.8,font=\scriptsize,right=0pt]  at (B) {$u_{_2}$};
    \node[scale=0.8,font=\scriptsize,right=0pt]  at (C) {$u_{_3}$};
    \node[scale=0.8,font=\scriptsize,left=0pt]  at (D) {$u_{_4}$};

    \node[scale=0.8,font=\scriptsize,left=0pt]  at (a) {$v_{_1}$};
    \node[scale=0.8,font=\scriptsize,right=0pt]  at (b) {$v_{_2}$};
    \node[scale=0.8,font=\scriptsize,right=0pt]  at (c) {$v_{_3}$};
    \node[scale=0.8,font=\scriptsize,left=0pt]  at (d) {$v_{_4}$};

    \draw[sgpos] (A)--(B)--(C);
    \draw[sgneg] (C)--(D);
    \draw[sgpos] (D)--(A);

    \draw[sgpos] (a)--(b);
    \draw[sgneg] (b)--(c);
    \draw[sgpos] (c)--(d)--(a);

    \draw[sgneg] (A)--(a);
    \draw[sgpos] (B)--(b);
    \draw[sgpos] (C)--(c);
    \draw[sgpos] (D)--(d);

    \foreach \p in {A,B,C,D,a,b,c,d}
        \node[sgv] at (\p) {};
\end{tikzpicture}
}
\caption{$\Cube$}
\end{subfigure}
\hfill
\begin{subfigure}[t]{0.3\textwidth}
\centering
\resizebox{!}{0.7\textwidth}{
\begin{tikzpicture}[scale=1]

    \coordinate (A) at (90:2.2);
    \coordinate (B) at (18:2.2);
    \coordinate (D) at (-54:2.2);
    \coordinate (E) at (-126:2.2);
    \coordinate (C) at (162:2.2);

    \coordinate (a) at (90:0.95);
    \coordinate (b) at (18:0.95);
    \coordinate (d) at (-54:0.95);
    \coordinate (e) at (-126:0.95);
    \coordinate (c) at (162:0.95);

    \node[above=0pt]  at (A) {$v_{_1}$};
    \node[right=0pt]  at (B) {$v_{_2}$};
    \node[right=0pt]  at (D) {$v_{_3}$};
    \node[left=0pt]  at (E) {$v_{_4}$};
    \node[left=0pt]  at (C) {$v_{_5}$};

    \node[above right=0pt]  at (a) {$u_{_1}$};
    \node[above right=0pt]  at (b) {$u_{_2}$};
    \node[right=0pt]  at (d) {$u_{_3}$};
    \node[left=0pt]  at (e) {$u_{_4}$};
    \node[above left=0pt]  at (c) {$u_{_5}$};

    \draw[sgpos1] (A)--(B)--(D)--(E)--(C)--cycle;

    \draw[sgpos1] (A)--(a);
    \draw[sgpos1] (B)--(b);
    \draw[sgpos1] (C)--(c);
    \draw[sgpos1] (D)--(d);
    \draw[sgpos1] (E)--(e);

    \draw[sgneg1] (a)--(d)--(c)--(b)--(e)--cycle;

    \foreach \p in {A,B,C,D,E,a,b,c,d,e}
        \node[sgv] at (\p) {};

\end{tikzpicture}
}
\caption{$\Pet$}
\end{subfigure}
\hfill

\caption{The signed graphs in $\mathcal F$. Blue solid edges are positive, and red dashed edges are negative.}
\label{fig:forbidden}

\end{figure}

Let $\Fc=\{K_4^+,\Prism,\Dia,\Gthree,\Cube,\Pet\}$ and $\F=\Fc\cup\{\Kfourstar\}$, which are depicted in~\Cref{fig:forbidden}. For later use, we fix the vertex labels of $\Kfourstar$, $\Gthree$, $\Cube$, and $\Pet$ as shown in~\Cref{fig:forbidden}. 

Throughout the paper, the membership in $\Fc$ and $\F$ is understood up to switching isomorphism. The family $\F$ consists of seven $2$-connected subcubic signed graphs of order at most ten, none of which admits a circular $3$-coloring. These graphs were found by hand. The exhaustive computation in~\Cref{app:small} verifies that the six members of $\Fc$ are precisely the $2$-connected cubic signed graphs of order at most ten that do not admit a circular $3$-coloring.

Building on this characterization, we prove our main result: a Brooks-type theorem for signed graphs of maximum degree three, which also settles the finiteness question of~\cite{BHNSW2024} for subcubic circular $3$-critical signed graphs.

\begin{theorem}\label{thm:obstructions}
A signed subcubic graph is circular $3$-colorable if and only if it contains no member of $\F$.
\end{theorem}

Every connected cubic subgraph of a subcubic graph is a component. Hence, for a connected graph, a copy of a graph in $\Fc$ must be the whole graph, and \Cref{thm:obstructions} implies the next corollary. It also implies that every connected subcubic signed graph with at least eleven vertices and no copy of $\Kfourstar$ is circular $3$-colorable.

\begin{corollary}\label[corollary]{thm:main}
For $\Delta=3$, every connected signed graph $\widehat{G}$ with maximum degree $\Delta$ satisfies $\chi_c(\widehat{G})\leq \Delta$, unless $\widehat{G}\in \mathcal{F}_0$ or $\widehat{G}$ contains $\Kfourstar$ as a subgraph.
\end{corollary}

Problem 4.2 in~\cite{BHNSW2024} asks whether there are finitely many $C_3^*$-critical signed graphs with $\Delta=3$. We answer this question positively.

\begin{corollary}\label[corollary]{cor:main2}
Up to switching isomorphism, there are only seven $3$-critical signed subcubic graphs, shown in~\Cref{fig:forbidden}.
\end{corollary}

\section{Auxiliary lemmas}\label{sec:preliminaries}

Let $\widehat{G}$ be a signed graph and let $\varphi\colon V(\widehat{G})\to \Z_6$ be an assignment. For an edge $xy\in E(\widehat{G})$, we say that the edge $xy$ is \emph{weakly violated} by $\varphi$ if $\dist(\varphi(x),\varphi(y))=1$ when $xy$ is positive, or $\dist(\varphi(x),\varphi(y))=2$ when $xy$ is negative; And we say that $xy$ is \emph{strongly satisfied} by $\varphi$ if $\dist(\varphi(x),\varphi(y))=3$ when $xy$ is positive, or $\dist(\varphi(x),\varphi(y))=0$ when $xy$ is negative. Let $\varphi:V(\widehat{G})\to\Z_6$ be an assignment, and let $\widehat{G}'$ be obtained from $\widehat{G}$ by switching on a vertex set $X$. The \emph{corresponding assignment} on $\widehat{G}'$ is the mapping $\varphi':V(\widehat{G}')\to\Z_6$ defined by $\varphi'(v)=\varphi(v)+3$ for $v\in X$ and $\varphi'(v)=\varphi(v)$ for $v\in V(\widehat{G}')\setminus X$. For $a\in\Z_6$, let $I(a)=\{a-1,a,a+1\}$.

\begin{observation}
Let $(G, \sigma)$ and $(G, \sigma')$ be two switching equivalent graphs. Let $\varphi$ be an assignment of $V(\widehat{G})$ and let $\varphi'$ be the corresponding assignment of $V(\widehat{G}')$. For any $e\in E(G)$, $e$ is weakly violated (or strongly satisfied) by $\varphi$ in $\widehat{G}$ if and only if $e$ is weakly violated (or strongly satisfied, respectively) by $\varphi'$ in $\widehat{G}'$.
\end{observation}

The classification of noncolorable $2$-connected cubic signed graphs on at most $10$ vertices stated in \Cref{lem:data} and the verification of the one-edge coloring property stated in~\Cref{lem:deletee} are given in~\Cref{app:small}.

\begin{lemma}\label[lemma]{lem:data}
Up to switching isomorphism, the six graphs in $\Fc$ are precisely the $2$-connected cubic signed graphs on at most $10$ vertices that are not circular $3$-colorable.
\end{lemma}

\begin{lemma}\label[lemma]{lem:deletee}
For each signed graph $\widehat{H}\in\F\setminus\{K_4^+\}$ and each edge $e\in E(\widehat{H})$, there is a circular $3$-coloring of $\widehat{H}-e$ (viewed as an assignment of $V(\widehat{H})$) that weakly violates $e$.
\end{lemma}

We first have the following observation about the signed graph $\Kfourstar$.
\begin{lemma}\label[lemma]{lem:safe}
Assume that a signed subcubic graph $\widehat{G}$ contains a proper subgraph $\widehat{H}$ isomorphic to $\Kfourstar$. For any $e\in E(\widehat{H})$, there is an endpoint $x$ of $e$ such that deleting $e$ and adding $xw$ for any $w\in V(\widehat{G})\setminus V(\widehat{H})$ creates neither a triangle nor a parallel edge.
\end{lemma}
\begin{proof}
We use the vertex labeling of $\Kfourstar$ given in~\Cref{fig:forbidden}. For each edge $e \in E(\widehat{H})$, we choose an endpoint according to the following rule: if $e$ is incident to $a$ (or $b$), then we choose that endpoint; if $e = cs$ (or $ds$), we choose the vertex $c$ (or $d$, respectively). Observe that the chosen endpoint and its two neighbors in $\widehat{H}$ that do not lie on $e$ all have degree three in $\widehat{H}$. Since none of these vertices has neighbors outside $\widehat{H}$, the assertion follows.
\end{proof}

\begin{lemma}\label[lemma]{lem:pairrepair}
Let $(e,f)$ be either an ordered pair of adjacent edges of $\Cube$ or an ordered pair of distinct edges of $\Pet$. Then there is a circular $3$-coloring of $\Cube-e$ or $\Pet-e$ that weakly violates $e$ and strongly satisfies $f$. 
\end{lemma}

\begin{proof}
We use the vertex labelings of $\Cube$ and $\Pet$ shown in~\Cref{fig:forbidden}. An automorphism of the underlying graph of a signed graph is called a \emph{switching automorphism} if the signature obtained by applying it is switching-equivalent to the original signature.

For the signed graph $\Cube$, we first assume that $e=u_1u_2$ and $f=u_2u_3$. Let $\varphi$ be a circular $3$-coloring of $\Cube-e$ defined by $\varphi(u_1)=0$, $\varphi(u_2)=5$, $\varphi(u_3)=2$, $\varphi(u_4)=3$, $\varphi(v_1)=5$, $\varphi(v_2)=3$, $\varphi(v_3)=4$, and $\varphi(v_4)=1$. A direct check shows that in $\Cube$, $e$ is weakly violated and $f$ is strongly satisfied by $\varphi$.

We next show that, for every ordered pair $(e,f)$ of adjacent edges, there is a switching automorphism that maps $(e,f)$ to $(u_1u_2,u_2u_3)$. Note that all six $4$-cycles of $\Cube$ are negative. Since the signs of these six faces determine the signature up to switching, every automorphism of the underlying cube is a switching automorphism. Moreover, the automorphism group of the cube acts transitively on ordered pairs of adjacent edges: we can map their common endpoint to $u_2$ and the two edges to $u_1u_2$ and $u_2u_3$, respectively. Thus, applying a suitable switching automorphism to the above coloring gives the required coloring for any ordered pair of adjacent edges.

\smallskip
For the signed graph $\Pet$, we assume that $e=v_1v_2$ and $f\in \{v_2u_2, v_3v_4, v_5u_5, v_4u_4, u_3u_5\}$. Let $\varphi$ be a circular $3$-coloring of $\Pet-e$ defined by $\varphi(v_1)=0$, $\varphi(v_2)=1$, $\varphi(v_3)=3$, $\varphi(v_4)=0$, $\varphi(v_5)=2$, $\varphi(u_1)=4$, $\varphi(u_2)=4$, $\varphi(u_3)=5$, $\varphi(u_4)=3$, and $\varphi(u_5)=5$. Then $e$ is weakly violated and each $f$ is strongly satisfied by $\varphi$.

We show that for any ordered pair of distinct edges $(e,f)$, there is a switching automorphism mapping $(e,f)$ to $(v_1v_2,g)$ for some $g\in \{v_2u_2, v_3v_4, v_5u_5, v_4u_4, u_3u_5\}$. For this purpose, we consider the permutations $\pi_1=(v_1\,v_2\,v_3\,v_4\,v_5)(u_1\,u_2\,u_3\,u_4\,u_5)$, $\pi_2=(u_1\,v_2)(u_3\,v_3)(u_5\,v_4)(u_4\,u_2)$, $\pi_3=(u_1\,v_5)(u_2\,v_3)(u_5\,u_3)(u_4\,v_4)$, and $\pi_4=(v_1\,v_2)(v_5\,v_3)(u_1\,u_2)(u_5\,u_3)$. Each of these permutations is an automorphism of the underlying Petersen graph. The permutations $\pi_1$ and $\pi_4$ preserve the signature, while the signatures obtained under $\pi_2$ and $\pi_3$ differ from the original one by switching at $\{v_3,u_2,u_3,u_4\}$ and $\{v_4,u_5,u_3,u_4\}$, respectively. Hence, all four are switching automorphisms.

We first show that the switching automorphisms generated by $\pi_1$ and $\pi_2$ act transitively on the edges of $\Pet$. The permutation $\pi_1$ acts transitively on the five edges of each of the cycle $v_1v_2v_3v_4v_5$, the cycle $u_1u_3u_5u_2u_4u_1$, and the five matching edges $v_iu_i$. Moreover, $\pi_2$ maps the edge $v_1v_2$ to the matching edge $v_1u_1$, and the matching edge $v_2u_2$ to the edge $u_1u_4$. Hence, the group generated by $\pi_1$ and $\pi_2$ acts transitively on all edges of $\Pet$.

We next use the switching automorphisms $\pi_3$ and $\pi_4$, both of which map $v_1v_2$ to itself. By applying $\pi_3$ and $\pi_4$, the remaining fourteen edges can be divided into the following five sets:
\[
\begin{gathered}
\{v_2u_2,v_2v_3,v_1u_1,v_5v_1\},
\{v_3v_4,u_2u_4,v_4v_5,u_4u_1\},
\{v_5u_5,u_1u_3,v_3u_3,u_5u_2\},
\{v_4u_4\},\quad \{u_3u_5\}.
\end{gathered}
\]
Within each set, every edge can be mapped to the first listed edge by applying $\pi_3$ and $\pi_4$. The first edge in each set is strongly satisfied by $\varphi$. Thus, every edge other than $v_1v_2$ can be mapped to a strongly satisfied edge while keeping $v_1v_2$ fixed.

Now let $(e,f)$ be any ordered pair of distinct edges of $\Pet$. By the transitivity established above, we can first map $e$ to $v_1v_2$. We can then use a switching automorphism generated by $\pi_3$ and $\pi_4$ to map the image of $f$ to a strongly satisfied edge, while fixing $v_1v_2$. Thus, a composition of these switching automorphisms maps $(e,f)$ to $(v_1v_2,g)$ for some strongly satisfied edge $g$. Pulling back $\varphi$ gives the required coloring.
\end{proof}

\begin{lemma}\label[lemma]{lem:petersen-deletion}
Let $\widehat{P}'$ be a signed graph switching isomorphic to $\Pet$ and let $v\in V(\widehat{P}')$ such that all three edges incident with $v$ are positive. Then $\widehat{P}'-v$ admits a circular $3$-coloring in which the set of colors of the neighbors of $v$ is not $\{t,t+2,t+4\}$ for any $t\in\Z_6$.
\end{lemma}

\begin{proof}
We use the vertex labelings of $\Pet$ shown in~\Cref{fig:forbidden}. We first claim that $\Pet$ is vertex-transitive under switching automorphisms. We consider the permutations $\pi_1=(v_1\,v_2\,v_3\,v_4\,v_5)(u_1\,u_2\,u_3\,u_4\,u_5)$ and $\pi_2=(u_1\,v_2)(u_3\,v_3)(u_5\,v_4)(u_4\,u_2)$. Note that they both preserve the adjacency. The permutation $\pi_1$ preserves the signature, while $\pi_2$ changes the signature precisely on the cut $\delta(\{v_3,u_2,u_3,u_4\})$. Thus, both are switching automorphisms. Since $\pi_1$ acts transitively on each of the two vertex sets $\{v_1,\ldots,v_5\}$ and $\{u_1,\ldots,u_5\}$, and $\pi_2$ maps $u_1$ to $v_2$, these two permutations show that $\Pet$ is vertex-transitive under switching automorphisms. Hence, we may assume that $v=v_1$ and $\widehat{P}'=\Pet$.

Let $\varphi$ be a circular $3$-coloring of $\Pet-v_1$ defined by $\varphi(v_2)=1$, $\varphi(v_3)=3$, $\varphi(v_4)=0$, $\varphi(v_5)=2$, $\varphi(u_1)=4$, $\varphi(u_2)=4$, $\varphi(u_3)=5$, $\varphi(u_4)=3$, and $\varphi(u_5)=5$. It is straightforward to see that the set of colors of the neighbors of $v$, which is $\{\varphi(v_2),\varphi(v_5),\varphi(u_1)\}=\{1,2,4\}$, is not in the form of $\{t,t+2,t+4\}$ for any $t\in\Z_6$.
\end{proof}

Let $xuy$ be a path in a signed graph $(G,\sigma)$. An edge $xy$ introduced in place of $xuy$ is called a \emph{virtual edge} if its sign satisfies $\tau(xy)=-\sigma(xu)\sigma(uy)$.

\begin{lemma}\label[lemma]{lem:local}
Let $xuy$ be a path in a signed graph $(G,\sigma)$, and let $\tau(xy)$ denote the sign of the virtual edge $xy$ replacing $xuy$. Given an assignment $\varphi:\{x,y\}\to\Z_6$, let $d=\dist(\varphi(x),\varphi(y))$ and let $r$ be the number of available colors at $u$. Then $r=d$ if $\tau(xy)=1$, and $r=3-d$ if $\tau(xy)=-1$. In either case, the available colors are consecutive whenever $r>0$.

Moreover, if $u$ has an additional uncolored neighbor $v$ and $r>0$, then the colors at $v$ compatible with at least one available color at $u$ form a set of $r+2$ consecutive colors.
\end{lemma}

\begin{proof}
If $\tau(xy)=1$, then the two edges of $xuy$ have opposite signs. Thus, the available colors at $u$ are either $I(\varphi(x))\cap I(\varphi(y)+3)$ or $I(\varphi(x)+3)\cap I(\varphi(y))$. In either case, this is a consecutive set of size $d$.

If $\tau(xy)=-1$, then the two edges of $xuy$ have the same sign. Thus, the available colors at $u$ are either $I(\varphi(x))\cap I(\varphi(y))$ or $I(\varphi(x)+3)\cap I(\varphi(y)+3)$. In either case, this is a consecutive set of size $3-d$. This proves the first assertion.

For the second assertion, let $S$ be the set of $r$ consecutive available colors at $u$. The available colors at $v$ are $\bigcup_{a\in S}I(a)$ when $uv$ is negative or $\bigcup_{a\in S}I(a+3)$ when $uv$ is positive. In either case, this is a consecutive set of size $r+2$.
\end{proof}

\subsection{List colorings on signed cycles}
In this section, all lists are subsets of $\Z_6$. A list is \emph{consecutive} if its colors are consecutive in the cyclic order on $\Z_6$. Given an assignment $L$, an \emph{$L$-coloring} is a coloring assigning each vertex $v$ a color in $L(v)$.

Suppose $v_i$ is an uncolored vertex on a cycle and $x_i$ is its unique neighbor outside the cycle. If $\varphi(x_i)=a_i$, the edge $v_ix_i$ allows the list $I(b_i)$ at $v_i$, where $b_i=a_i$ if $v_ix_i$ is negative, and $b_i=a_i+3$ if $v_ix_i$ is positive. 
When an edge is added between two such neighbors, its sign can be chosen to impose either $\dist(b_i,b_j)\ge2$ or $\dist(b_i,b_j)\leq 1$.

\begin{lemma}\label[lemma]{lem:trianglelists}
Let $v_1v_2v_3$ be a signed triangle. Assume that $v_i$ has list $I(b_i)$ for each $i\in\{1,2,3\}$.
\begin{enumerate}[label=\textup{(\roman*)}]
\item\label{T1} If the triangle is all-negative, then it is not list-colorable exactly when $\{b_1,b_2,b_3\}=\{t,t+2,t+4\}$ for some $t\in\Z_6$.
\item\label{T2} If the triangle is all-positive and $\dist(b_1,b_2)\geq 2$, then it is list-colorable.
\end{enumerate}
\end{lemma}
\begin{proof}
For~\ref{T1}, suppose that $\dist(b_i,b_j)\le 1$ for some distinct $i,j\in\{1,2,3\}$. Without loss of generality, assume that $i=1$ and $j=2$. Then $I(b_1)\cap I(b_2)$ contains at least two elements, say $x$ and $y$, with $\dist(x,y)=1$. Since $I(x)$ and $I(y)$ are distinct $3$-element subsets of $\Z_6$, at least one of them intersects $I(b_3)$. Without loss of generality, suppose that $I(x)\cap I(b_3)\ne\emptyset$, and choose $z\in I(x)\cap I(b_3)$. We can then color $v_1$ and $v_2$ with $x$, and color $v_3$ with $z$, yielding a proper list-coloring of the triangle. Conversely, suppose that $\{b_1, b_2, b_3\} = \{t, t+2, t+4\}$ for some $t \in \Z_6$ and that the triangle admits a list-coloring $\phi$. Without loss of generality, we assume that $b_1=t$, $b_2=t+2$, and $b_3=t+4$. Since $v_1v_2$ is a negative edge, we must have $\dist(\phi(v_1), \phi(v_2)) \le 1$. This implies $\phi(v_1) \neq t-1$; otherwise, every color in $I(b_2)$ would be at circular distance of at least $2$ from $\phi(v_1)$, yielding a contradiction. A symmetric argument shows that $\phi(v_1) \neq t+1$. Consequently, we must have $\phi(v_1) = t$, which forces $\phi(v_2) = t+1$ and $\phi(v_3) = t-1$. However, this contradicts the requirement that $v_2v_3$ is a negative edge.

For~\ref{T2}, without loss of generality, we may assume that $(b_1,b_2)$ is either $(0,2)$ or $(0,3)$.

Suppose that $(b_1,b_2)=(0,2)$. Since $\{0,5\}\subset I(b_1)$ and $\{2,3\}\subset I(b_2)$, we may consider the two triples $(0,2,4)$ and $(5,3,1)$. In each triple, the colors are pairwise at circular distance $2$, so both satisfy the coloring condition on the all-positive triangle. Moreover, the two possible colors $4$ and $1$ for the third vertex are antipodal. Since $I(b_3)$ consists of three consecutive colors, it contains exactly one of these two colors. Thus, one of the two triples gives a valid $L$-coloring.

Suppose that $(b_1,b_2)=(0,3)$. Since $\{0,1\}\subset I(b_1)$ and $\{4,3\}\subset I(b_2)$, we may consider the two triples $(0,4,2)$ and $(1,3,5)$. Again, both triples satisfy the coloring condition on the all-positive triangle, and the two possible colors $2$ and $5$ for the third vertex are antipodal. Hence, exactly one of them belongs to $I(b_3)$, yielding a valid $L$-coloring.
\end{proof}

Recall that two colors in $\Z_6$ are antipodal if their circular distance is exactly $3$. Note that the colors assigned to the endpoints of a positive edge must be distinct if they have the same parity, and antipodal if they have different parities. For a negative edge, the endpoint colors must be equal if they have the same parity, and must not be antipodal if they have different parities.

\begin{lemma}\label[lemma]{lem:compensation}
Let $\widehat{C}$ be a negative cycle with a unique negative edge $xy$ and let $L$ be a list assignment on $\widehat{C}$ such that each list contains two even colors and $L(z)$ contains all three even colors for some $z\in V(\widehat{C})\setminus\{x,y\}$. Then $\widehat{C}$ admits an $L$-coloring.
\end{lemma}

\begin{proof}
We shall only use even colors from the list assignments. Note that a positive edge requires its endpoints to receive distinct even colors, and a negative edge requires them to receive the same color. We choose an even color in $L(x)\cap L(y)$ and assign it to vertices $x$ and $y$. We then extend this coloring greedily along the two remaining subpaths of $\widehat{C}-z$. Finally, color $z$ differently from its two neighbors.
\end{proof}

\begin{lemma}\label[lemma]{lem:four}
Let $\widehat{C}$ be a negative cycle and let $L$ assign four consecutive colors of $\Z_6$ to each vertex of $\widehat{C}$. Then $\widehat{C}$ admits an $L$-coloring. 
\end{lemma}

\begin{proof}
Let the vertices of $\widehat{C}$ be $v_0,\ldots,v_{k-1}$ in cyclic order. Since any four consecutive colors in $\Z_6$ contain exactly one antipodal pair, we denote the unique antipodal pair in $L(v_i)$ by $A_i$.

We first consider colorings in which each vertex $v_i$ is assigned a color from $A_i$. For each edge $v_iv_{i+1}$, the coloring condition requires different parities at its ends precisely when either the edge is positive and $A_i=A_{i+1}$, or the edge is negative and $A_i\ne A_{i+1}$. Let $m$ be the number of edges for which different parities are required under this choice of antipodal pairs. After choosing a color at one vertex, the required parity relations determine the colors at the remaining vertices successively around $\widehat{C}$. The coloring condition on the last edge is satisfied if and only if $m$ is even.

Suppose that $m$ is odd. If $A_{i-1}\ne A_{i+1}$ for some $i$, we can choose an antipodal pair $Q\ne A_i$ so that exactly one of the equalities $A_{i-1}=A_i$ and $A_i=A_{i+1}$ changes when $A_i$ is replaced by $Q$. Since $Q\ne A_i$, the list $L(v_i)$ contains exactly one color from $Q$. Color $v_i$ with the unique color in $L(v_i)\cap Q$. Since exactly one of the equalities $A_{i-1}=A_i$ and $A_i=A_{i+1}$ changes, the parity requirement for exactly one of the two incident edges changes. Thus, the number of edges requiring different parities changes by exactly one and becomes even. We can then choose the colors at the remaining vertices successively around $\widehat{C}$ to obtain an $L$-coloring.

We may therefore assume that $A_i=A_{i+2}$ for every $i$. If $k$ is odd, all the pairs $A_i$ are equal, and $m$ is simply the number of positive edges of $\widehat{C}$. This number is even because $\widehat{C}$ is negative and has odd length. Thus, the initial choice of antipodal pairs already gives an $L$-coloring.

Hence, we may assume that $k$ is even. In this case, at most two distinct antipodal pairs occur among all sets $A_i$. Choose an antipodal pair $Q$ different from all of them. Since $Q\ne A_i$ for every $i$, each list $L(v_i)$ contains exactly one color from $Q$. Let $\varphi(v_i)$ be this color. Some edge $v_\ell v_{\ell+1}$ of $\widehat{C}$ must
be properly colored by $\varphi$. Otherwise, the colors at the ends of every positive edge would be equal, while those at the ends of every negative edge would be antipodal. Thus, the parity of the color would change precisely on the negative edges, which is impossible since $\widehat{C}$ is negative.

Suppose first that $A_\ell\ne A_{\ell+1}$. Since $A_i=A_{i+2}$ for every $i$, we have $A_{\ell-1}=A_{\ell+1}$ and $A_{\ell+2}=A_\ell$. Use $Q$ as the antipodal pair at $v_\ell$ and $v_{\ell+1}$, and color these two vertices with $\varphi(v_\ell)$ and $\varphi(v_{\ell+1})$, respectively. Keep the original antipodal pairs at all other vertices. The antipodal pairs at the ends of $v_{\ell-1}v_\ell$ and $v_{\ell+1}v_{\ell+2}$ remain distinct, while those at the ends of $v_\ell v_{\ell+1}$ become equal. Thus, the number of edges requiring different parities changes by one and becomes even. Moreover, $v_\ell v_{\ell+1}$ is properly colored by $\varphi$.

Suppose now that $A_\ell=A_{\ell+1}$. Then all the antipodal pairs $A_i$ are equal; denote this antipodal pair by $A$. Let $R$ be the third antipodal pair, different from both $A$ and $Q$. Use $R$ and $Q$ as the antipodal pairs at $v_\ell$ and $v_{\ell+1}$, respectively, and keep $A$ as the antipodal pair at all other vertices. Color $v_\ell$ with the unique color in $L(v_\ell)\cap R$, and keep $\varphi(v_{\ell+1})$ at $v_{\ell+1}$. Since the unique colors in $L(v_\ell)\cap Q$ and $L(v_\ell)\cap R$ have opposite parities, the parity of the color at $v_\ell$ changes. Meanwhile, the antipodal pairs at the ends of $v_\ell v_{\ell+1}$ change from equal to distinct, so the required parity relation on this edge also changes. Hence, $v_\ell v_{\ell+1}$ remains properly colored. Moreover, the antipodal pairs at the ends of each of the three edges $v_{\ell-1}v_\ell$, $v_\ell v_{\ell+1}$, and $v_{\ell+1}v_{\ell+2}$ change from equal to distinct. Thus, the number of edges requiring different parities changes by an odd number, so it becomes even.

In either case, we have a choice of antipodal pairs for which the number of edges requiring different parities is even, together with fixed colors at $v_\ell$ and $v_{\ell+1}$ that properly color $v_\ell v_{\ell+1}$. We can therefore choose the colors at the remaining vertices successively along the path obtained by deleting $v_\ell v_{\ell+1}$ from $\widehat{C}$. Since the number of edges requiring different parities is even and $v_\ell v_{\ell+1}$ is already properly colored, the color obtained at $v_{\ell+1}$ agrees with its fixed color. Thus, $\widehat{C}$ admits an $L$-coloring.
\end{proof}

\begin{lemma}\label[lemma]{lem:sixlist}
Let $\widehat{C}=v_0v_1\cdots v_5v_0$ be an all-positive $6$-cycle. For each $i\in \{0,1,\ldots,5\}$, let $b_i\in \Z_6$ such that $\dist(b_{2j},b_{2j+1})\geq 2$ for each $j\in \{0,1,2\}$ and let $L(v_i)=I(b_i)$. Then $\widehat{C}$ has an $L$-coloring.
\end{lemma}

\begin{proof}
We first consider an all-positive path $P=uvw$ of length two, where $L(u)=I(a)$, $L(v)=I(b)$, and $L(w)=I(c)$, with $\dist(a,b)\ge2$. If $c\ne a+3$, then $I(a)\cap I(c)\ne\emptyset$. For any prescribed colors $\phi(u)=x\in I(a)$ and $\phi(w)=z\in I(a)\cap I(c)$, we can extend the coloring to $P$ by setting $\phi(v)=a+3$, since $a+3\in I(b)$ and is compatible with every color in $I(a)$.

We then consider the case $c=a+3$. Let $U$ and $V$ be the sets of colors that can appear at $u$ and $w$, respectively, in an $L$-coloring of $P$.
\begin{claim}\label[claim]{eq:antipodal}
$U=I(a)\setminus\{2b-c\}$ and $V=I(c)\setminus\{b\}.$ In particular, $|U|\ge2$ and $|V|=2$.   
\end{claim}
\begin{proof*}
By the permutation, we may assume that $a=0$ and $c=3$. Then $I(a)=\{5,0,1\}$, $I(c)=\{2,3,4\}$, and $b\in\{2,3,4\}$.

If $b=2$, the middle vertex $v$ can receive color $1$ or $2$. When $\phi(v)=1$, the possible colorings $(\phi(u),\phi(v),\phi(w))$ are $(5,1,3)$ and $(5,1,4)$. When $\phi(v)=2$, they are $(0,2,4)$ and $(5,2,4)$. Thus, $U=\{0,5\}$ and $V=\{3,4\}$.

If $b=3$, the middle vertex can receive color $2$ or $4$. For $\phi(v)=2$, the possible colorings are $(0,2,4)$ and $(5,2,4)$, while for $\phi(v)=4$, they are $(0,4,2)$ and $(1,4,2)$. Thus, $U=\{0,1,5\}$ and $V=\{2,4\}$.

If $b=4$, the middle vertex can receive color $4$ or $5$. For $\phi(v)=4$, the possible colorings are $(0,4,2)$ and $(1,4,2)$, while for $\phi(v)=5$, they are $(1,5,2)$ and $(1,5,3)$. Thus, $U=\{0,1\}$ and $V=\{2,3\}$.

We complete the proof of the claim.
\end{proof*}

If no two of $b_0,b_2,b_4$ are antipodal, then all three intersections $I(b_{2j-2})\cap I(b_{2j})$ are nonempty. Choose $\phi(v_{2j})\in I(b_{2j-2})\cap I(b_{2j}),~\phi(v_{2j+1})=b_{2j}+3$, where $j$ is taken modulo three. The assumptions on consecutive list centers ensure that these colors belong to their lists and are compatible along every edge of $\widehat{C}$.

Suppose next that two pairs among $b_0,b_2,b_4$ are antipodal. Without loss of generality we may assume that $(b_0,b_2,b_4)=(0,3,0)$. By~\Cref{eq:antipodal}, the paths $v_0v_1v_2$ and $v_2v_3v_4$ each allow at least two colors at $v_2$. Both sets are contained in $I(3)$, so they have a common color. We can therefore color both paths consistently. The colors at $v_0$ and $v_4$ then belong to $I(0)$. Since $\dist(b_4,b_5)\geq 2$, we can color $v_5$ with $3$.

Finally, suppose that exactly one pair among $b_0,b_2,b_4$ is antipodal. We may assume that $(b_0,b_2,b_4)=(0,3,q)$, where $q\in\{1,2,4,5\}$. By~\Cref{eq:antipodal}, the colors that can appear at $v_0$ in an $L$-coloring of $v_0v_1v_2$ form the set $I(0)\setminus\{2b_1-3\}$. If $q=1$ or $5$, then $I(0)\cap I(q)$ contains two colors, so we can choose $\phi(v_0)\in I(0)\cap I(q)$. If $q=2$ or $4$, these intersections are $\{1\}$ and $\{5\}$, respectively. Thus, such a choice is always possible unless $q=b_1=2$ or $q=b_1=4$. Whenever it is possible, choose $\phi(v_0)\in I(0)\cap I(q)$ and color $v_0v_1v_2$ accordingly. Next, choose $\phi(v_4)\in I(3)\cap I(q)$, set $\phi(v_3)=0$, and set $\phi(v_5)=q+3$. These choices color the remaining two paths.

It remains to consider $q=b_1=2$ or $q=b_1=4$. By reflecting the colors if necessary, we may assume that $(b_0,b_1,b_2,b_3,b_4,b_5)=(0,2,3,b_3,2,b_5), \text{where}~b_3\in\{5,0,1\}, \text{and}~ b_5\in\{4,5,0\}$. If $b_5\in\{4,5\}$, the assignment $(0,2,4,0,2,4)$ is an $L$-coloring of $\widehat{C}$. If $b_5=0$, the assignment $(5,2,4,0,3,1)$ is an $L$-coloring of $\widehat{C}$. This completes the proof.
\end{proof}

\begin{lemma}\label[lemma]{lem:k4star}
The graph $\Kfourstar$ is not circular $3$-colorable.
\end{lemma}
\begin{proof}
We use the vertex labeling of $\Kfourstar$ given in~\Cref{fig:forbidden}. Suppose that $\Kfourstar$ admits a circular $3$-coloring $\varphi$. Since $abc$ is a positive triangle, its vertices must receive three colors that are pairwise at circular distance at least two. In $\Z_6$, this forces the three colors to be pairwise at circular distance exactly two. The same holds for the positive triangle $abd$. Since the two triangles share the edge $ab$, and there is a unique color at circular distance at least two from both $\varphi(a)$ and $\varphi(b)$, we must have $\varphi(c)=\varphi(d)$.

However, the positive edge $cs$ requires $\dist(\varphi(c),\varphi(s))\geq 2$, whereas the negative edge $ds$ requires $\dist(\varphi(d),\varphi(s))\leq 1$, a contradiction.
\end{proof}

\section{Proof of~\Cref*{thm:obstructions}}\label{sec:minimal}

Let $\widehat{G}$ be a counterexample to \Cref{thm:obstructions} with the fewest vertices, and subject to this, the fewest edges. Hence, $\widehat{G}$ is a signed subcubic graph, contains no subgraph switching isomorphic to a member of $\F$, and is not circular $3$-colorable. Moreover, for every subcubic signed graph $\widehat{H}$ containing no subgraph switching isomorphic to a member of $\F$, if either $|V(\widehat{H})|<|V(\widehat{G})|$ or $|V(\widehat{H})|=|V(\widehat{G})|$ and $|E(\widehat{H})|<|E(\widehat{G})|$, then it is circular $3$-colorable. In particular, every proper subgraph of $\widehat{G}$ is circular $3$-colorable.

\begin{observation}\label[observation]{lem:minimal}
Every smaller noncolorable subcubic signed graph contains a subgraph switching isomorphic to a member of $\F$. Moreover, $\widehat{G}$ is connected, has no cut-vertex, and has minimum degree at least two.
\end{observation}

\begin{lemma}\label[lemma]{2tri}
No vertex of degree two in $\widehat{G}$ belongs to a triangle.
\end{lemma}
\begin{proof}
Suppose that $vxy$ is a triangle in $\widehat{G}$ and $d_G(v)=2$. By possible switching, we may assume that the triangle $vxy$ is either all-positive or all-negative. By \Cref{lem:minimal}, the subgraph $\widehat{G}' = \widehat{G} - \{v,x,y\}$ admits a circular $3$-coloring. Since each of $x$ and $y$ has at most one neighbor outside the triangle, their available color lists each contain a consecutive triple. Let $I(a)$ be such a consecutive triple at $x$. Note that all six colors are available at $v$. In the positive case, we assign $v$ the temporary list $I(a+3)$, allowing the coloring to extend to the entire graph by \Cref{lem:trianglelists}\ref{T2}. In the negative case, we assign $v$ the temporary list $I(a)$, where the repeated centers successfully avoid the obstruction specified in \Cref{lem:trianglelists}\ref{T1}. Consequently, the coloring extends to $\widehat{G}$, yielding a contradiction.
\end{proof}

\begin{lemma}\label[lemma]{lem:cubic}
The graph $\widehat{G}$ is cubic.
\end{lemma}
\begin{proof}
Suppose to the contrary that $\widehat{G}$ contains a $2$-vertex $v$ with two neighbors $x$ and $y$. By~\Cref{2tri}, we have $xy \notin E(\widehat{G})$. Let $\widehat{H}$ be the graph obtained from $\widehat{G}-v$ by adding the edge $e = xy$ with sign $-\sigma(xv)\sigma(vy)$. Then $\widehat{H}$ is simple, connected, and smaller than $\widehat{G}$. Any circular $3$-coloring of $\widehat{H}$ can be extended to $\widehat{G}$ by \Cref{lem:local}. Thus, $\widehat{H}$ is non-colorable, and by \Cref{lem:minimal}, it contains a subgraph $\widehat{F}$ that is switching isomorphic to a member of $\mathcal{F}$. Note that the edge $e$ must belong to $\widehat{F}$, as otherwise $\widehat{F}$ would already be a subgraph of $\widehat{G}$.

If $\widehat{F}$ is cubic, all of its vertices retain their full degree in $\widehat{F}$, and connectedness implies that $\widehat{H} = \widehat{F}$. Suppose instead that $\widehat{F}$ is switching isomorphic to $\Kfourstar$, and let $s$ be its unique vertex of degree two. Replacing the edge $e$ in $\widehat{F}$ with the path $xvy$ yields a subgraph of $\widehat{G}$ in which every vertex other than $v$ and $s$ has degree three, while $v$ has degree two in $\widehat{G}$. Consequently, no edges can leave this subgraph except possibly at $s$. Since $\widehat{G}$ has no cut-vertex, this subgraph is all of $\widehat{G}$, forcing $\widehat{H} = \widehat{F}$ once again.

If $\widehat{H}$ is switching isomorphic to $K_4^+$, our choice of the sign for $e$ ensures that $\widehat{G}$ is switching isomorphic to $\Kfourstar$, a contradiction. Otherwise, \Cref{lem:deletee} provides a coloring of $\widehat{H}-e$ that weakly violates $e$. By \Cref{lem:local}, at least one color remains available at $v$, allowing the coloring to be extended to $\widehat{G}$ and thereby yielding a contradiction.
\end{proof}

By \Cref{lem:minimal,lem:cubic,lem:data}, $\widehat{G}$ is a $2$-connected cubic graph with at least $12$ vertices. In particular, $\widehat{G}$ has no bridge. Thus for every nonempty proper subset $S\subset V(\widehat{G})$, each component of $\widehat{G}-S$ is joined to $S$ by at least two edges. In a reduction, we do not assume that the smaller graph is colorable merely because it has fewer vertices: \Cref{lem:minimal} requires us to exclude or treat any copy of a graph in $\F$ created by the newly added edges.

\subsection[Excluding 3-cycles]{Excluding $3$-cycles}\label{sec:triangles}

\begin{lemma}\label[lemma]{noneg}
The graph $\widehat{G}$ contains no negative triangle.
\end{lemma}
\begin{proof}
Suppose that $xyz$ is a negative triangle in $\widehat{G}$. By possible switching, we may assume that the edges $xy$, $yz$, and $xz$ are all negative. Since $\widehat{G}$ is cubic, let $u$, $v$, and $w$ denote the neighbors of $x$, $y$, and $z$ outside the triangle, respectively. By the minimality of $\widehat{G}$, the subgraph $\widehat{O}:= \widehat{G}\setminus \{x,y,z\}$ admits a circular $3$-coloring.

If any two of $u$, $v$, and $w$ are identical, their corresponding list centers are equal or antipodal. Hence, they cannot form the three distinct centers specified in \Cref{lem:trianglelists}\ref{T1}. Consequently, every coloring of $\widehat{O}$ extends to the triangle, which implies that $u$, $v$, and $w$ must be distinct. We then switch at these three vertices so that the edges $xu$, $yv$, and $zw$ become positive. In this coordinate system, a coloring $\varphi$ of $\widehat{O}$ fails to extend if and only if $\{\varphi(u), \varphi(v), \varphi(w)\} = \{t, t+2, t+4\}$ for some $t \in \Z_6$.

Let $\widehat{H}$ be the graph obtained from $\widehat{O}$ by adding a new vertex $p$ along with the positive edges $pu$, $pv$, and $pw$. Note that $\widehat{H}$ is connected. If $\widehat{H}$ had a circular $3$-coloring, the colors of $u,v,w$ could not form $\{t,t+2,t+4\}$ for any $t\in\Z_6$, since no color could then be assigned to $p$. By~\Cref{lem:trianglelists}\ref{T1}, the coloring would extend to the triangle, yielding a circular $3$-coloring of $\widehat{G}$, a contradiction. Thus, $\widehat{H}$ is not circular $3$-colorable.

Next, we verify that $\widehat{H}$ has no cut-vertex. Since each component of $\widehat{O}$ has at least two edges to the triangle, $\widehat{O}$ is connected. For any vertex $r \in V(\widehat{O})$, every component of $\widehat{O} - r$ must contain at least one of the remaining vertices in $\{u, v, w\}$; otherwise, $\widehat{G} - r$ would be disconnected. The vertex $p$ joins these components in $\widehat{H} - r$, whereas $\widehat{H} - p = \widehat{O}$ remains connected. Thus, $\widehat{H}$ has no cut-vertex.

The graph $\widehat{H}$ is cubic and has $|V(\widehat{G})| - 2 \ge 10$ vertices. Furthermore, $\widehat{H}$ cannot contain $\Kfourstar$ as a subgraph, because any proper copy of $\Kfourstar$ would possess a cut-vertex at its unique vertex of degree two. Therefore, by \Cref{lem:minimal,lem:data}, since $\widehat{H}$ is connected, $\widehat{H}$ must be switching isomorphic to the Petersen graph $\Pet$, forcing $|V(\widehat{G})| = 12$.

Finally, the deletion property in \Cref{lem:petersen-deletion} yields a coloring of $\widehat{H} - p$ whose colors at $u$, $v$, and $w$ avoid the forbidden configuration as $\{t,t+2,t+4\}$. Its hypothesis is satisfied because $pu$, $pv$, and $pw$ are positive edges. This circular $3$-coloring then extends to the triangle by \Cref{lem:trianglelists}\ref{T1}, leading to a contradiction.
\end{proof}

\begin{lemma}\label[lemma]{trianglecommonedge}
No two triangles of $\widehat{G}$ share an edge.
\end{lemma}
\begin{proof}
Assume to the contrary that two triangles $xyu$ and $xyv$ in $\widehat{G}$ share an edge $xy$. Note that the vertex $u$ is not adjacent with the vertex $v$, as otherwise the degree bound would imply $\widehat{G}$ is isomorphic to $K_4$, which contradicts the fact that $\widehat{G}$ has at least $12$ vertices. Let $p$ and $q$ denote the respective neighbors of $u$ and $v$ outside the triangles. These two vertices are distinct: if $p = q$, then this vertex would act as a cut-vertex separating the diamond from the rest of $\widehat{G}$.

By \Cref{noneg}, both triangles are positive. By possible switching, we assume that the five edges of the diamond and the edges $up$ and $vq$ are all positive. We then obtain a new graph $\widehat{H}$ by replacing the diamond with a single new vertex $z$ along with the positive edges $pz$ and $qz$. Consequently, $\widehat{H}$ is connected. It has $|V(\widehat{G})| - 3 \ge 9$ vertices, and $z$ is a vertex of degree two. Moreover, $\widehat{H}$ contains no cubic member of $\mathcal{F}$. If $\widehat{H}$ contained a copy of $\Kfourstar$, this copy would have to contain $z$ as its unique vertex of degree two, since otherwise it would already be a subgraph of $\widehat{G}$. All of its vertices would then retain their full degree in $\widehat{H}$, forcing $\widehat{H} = \Kfourstar$ by connectedness, which contradicts the number of vertices of $\widehat{H}$. Thus, $\widehat{H}$ is colorable by \Cref{lem:minimal}.

Let $\varphi$ be a circular $3$-coloring of $\widehat{H}$. We retain its color assignments outside the diamond and define the colors on the diamond vertices as follows: $\varphi(u) = \varphi(v) = \varphi(z), \varphi(x) = \varphi(z) + 2,$ and $\varphi(y) = \varphi(z) + 4.$
Under this assignment, all five edges of the diamond and the two edges incident to $p$ and $q$ are satisfied. This yields a circular $3$-coloring of $\widehat{G}$, leading to a contradiction.
\end{proof}

\begin{lemma}\label[lemma]{lem:positive-triangle}
The graph $\widehat{G}$ contains no positive triangle.
\end{lemma}
\begin{proof}
Suppose that $xyz$ is a positive triangle in $\widehat{G}$. Let $u$, $v$, and $w$ denote the neighbors of $x$, $y$, and $z$ outside the triangle, respectively. By \Cref{trianglecommonedge}, these neighbors are distinct. By possible switching, we may assume that all six edges $xy$, $yz$, $zx$, $xu$, $yv$, and $zw$ are positive. The subgraph $\widehat{O} = \widehat{G} - \{x,y,z\}$ is connected, since each of its components has at least two edges incident to the triangle.

By \Cref{lem:trianglelists}\ref{T2}, a circular $3$-coloring $\varphi$ of $\widehat{O}$ extends to the triangle whenever some pair among $\varphi(u)$, $\varphi(v)$, and $\varphi(w)$ has a distance of at least two. At least one of the potential edges $uv$, $vw$, or $wu$ must be absent in $\widehat{O}$, as otherwise those six vertices would form a cubic component, which contradicts~that $|V(\widehat{G})|\geq 12$. Without loss of generality, we assume that $uv \notin E(\widehat{O})$ and define $\widehat{H} = \widehat{O} + uv$, taking $uv$ to be a positive edge.

If $\widehat{H}$ is circular $3$-colorable, its coloring naturally extends to $\widehat{G}$. Otherwise, by \Cref{lem:minimal}, $\widehat{H}$ contains a subgraph $\widehat{F}$ belonging to $\mathcal{F}$. Since $\widehat{H}$ is connected and $w$ is a vertex of degree two, $\widehat{F}$ cannot be a cubic member of $\mathcal{F}$ and thus must be $\Kfourstar$. Moreover, the new edge $uv$ must belong to $\widehat{F}$, and $w$ cannot belong to $V(\widehat{F})$; indeed, if $w \in V(\widehat{F})$, it would be the unique vertex of degree two in $\widehat{F}$, forcing $\widehat{H} = \widehat{F}$, which contradicts the fact that $|V(\widehat{H})| \geq 9$.

By \Cref{lem:safe}, one endpoint of $uv$, say $u$, can be joined to $w$ upon the deletion of $uv$, without creating any new triangle or parallel edge. Let $\widehat{H}' = \widehat{O} + uw$ with $uw$ positive. Since no two triangles in $\widehat{O}$ share an edge by \Cref{trianglecommonedge} and the new edge lies in no triangle, $\widehat{H}'$ contains no copy of $\Kfourstar$. Furthermore, since $\widehat{H}'$ is connected and $v$ has degree two, it contains no cubic member of $\mathcal{F}$ either. Consequently, $\widehat{H}'$ is colorable by \Cref{lem:minimal}. The positive edge $uw$ then provides the required distance between the corresponding external colors, allowing the coloring to extend to the triangle by \Cref{lem:trianglelists}\ref{T2}, which yields a contradiction.
\end{proof}

\subsection[Excluding 4-cycles]{Excluding $4$-cycles}
\begin{proposition}\label[proposition]{prop:four}
The graph $\widehat{G}$ contains no $4$-cycle.
\end{proposition}
\begin{proof}
Suppose that $\widehat{C}=v_1v_2v_3v_4v_1$ is a $4$-cycle in $\widehat{G}$. For each $i\in\{1,2,3,4\}$, let $x_i$ denote the neighbor of $v_i$ outside $\widehat{C}$, and let $\widehat{O}=\widehat{G}-V(\widehat{C})$. Since $\widehat{G}$ is triangle-free, consecutive external neighbors are distinct. We consider two cases according to the sign of $\widehat{C}$.

Suppose first that $\widehat{C}$ is positive. By possible switching, we assume that all of its edges are positive. We then consider the pairing $\{12,34\}$.

Let $\widehat{H}$ be the graph obtained from $\widehat{O}$ by adding two new vertices $y$ and $z$ along with the edges $yx_1, yx_2, yz, zx_3, zx_4$. \Cref{fig:positive4-reduction} illustrates the reduction used for a positive $4$-cycle. We choose the signs of these new edges such that any circular $3$-coloring $\phi$ of $\widehat{H}$—with $p = \phi(y)$, $q = \phi(z)$, and $b_i=\phi(x_i)$ if $v_ix_i$ is negative and $b_i=\phi(x_i)+3$ if $v_ix_i$ is positive, satisfies
$$
    \dist(b_1, p) \ge 2, \quad \dist(b_2, p) \le 1, \quad \dist(p, q) \le 1, \quad \dist(b_3, q) \ge 2, \quad \dist(b_4, q) \le 1.
$$
The restriction of this coloring to $\widehat{O}$ then extends to $\widehat{G}$ by assigning $(p+3, p, q+3, q)$ to the cycle $\widehat{C}$. The graph $\widehat{H}$ is simple, cubic, and connected, since the connected gadget replacing $\widehat{C}$ intersects every component of $\widehat{O}$.

\begin{figure}[htbp]
\centering

\tikzset{
    vtx/.style={
        circle,
        draw=black,
        fill=white,
        inner sep=1.2pt,
        minimum size=2pt,
        font=\small
    },
    posedge/.style={draw=blue, line width=0.9pt},
    auxedge/.style={draw=black, line width=0.9pt},
    region/.style={
        draw=gray!70,
        rounded corners=8pt,
        fill=gray!10,
        line width=0.8pt
    }
}

\begin{minipage}[t]{0.47\textwidth}
\centering
\begin{tikzpicture}[scale=1.0]

    \node[vtx] (x1) at (-1.8,1.0) {};
    \node[vtx] (x2) at (1.8,1.0) {};
    \node[vtx] (x3) at (1.8,-1.0) {};
    \node[vtx] (x4) at (-1.8,-1.0) {};

    \node[vtx] (v1) at (-0.8,0.8) {};
    \node[vtx] (v2) at (0.8,0.8) {};
    \node[vtx] (v3) at (0.8,-0.8) {};
    \node[vtx] (v4) at (-0.8,-0.8) {};

    \node[above left=2pt]  at (x1) {$x_1$};
    \node[above right=2pt] at (x2) {$x_2$};
    \node[below right=2pt] at (x3) {$x_3$};
    \node[below left=2pt]  at (x4) {$x_4$};

    \node[above=2pt] at (v1) {$v_1$};
    \node[above=2pt] at (v2) {$v_2$};
    \node[below=2pt] at (v3) {$v_3$};
    \node[below=2pt] at (v4) {$v_4$};

    \draw[posedge] (v1)--(v2);
    \draw[posedge] (v2)--(v3);
    \draw[posedge] (v3)--(v4);
    \draw[posedge] (v4)--(v1);

    \draw[auxedge] (v1)--(x1);
    \draw[auxedge] (v2)--(x2);
    \draw[auxedge] (v3)--(x3);
    \draw[auxedge] (v4)--(x4);

    \node at (0,0) {$C$};

\end{tikzpicture}

\vspace{2mm}
(a) The original graph
\end{minipage}
\hfill
\begin{minipage}[t]{0.47\textwidth}
\centering
\begin{tikzpicture}[scale=1.0]

    \node[vtx] (x1) at (-1.8,1.0) {};
    \node[vtx] (x2) at (1.8,1.0) {};
    \node[vtx] (x3) at (1.8,-1.0) {};
    \node[vtx] (x4) at (-1.8,-1.0) {};

    \node[vtx] (y) at (0,0.65) {};
    \node[vtx] (z) at (0,-0.65) {};

    \node[above left=2pt]  at (x1) {$x_1$};
    \node[above right=2pt] at (x2) {$x_2$};
    \node[below right=2pt] at (x3) {$x_3$};
    \node[below left=2pt]  at (x4) {$x_4$};

    \node[above=2pt] at (y) {$y$};
    \node[below=2pt] at (z) {$z$};

    \draw[auxedge] (y)--(x1);
    \draw[auxedge] (y)--(x2);
    \draw[auxedge] (y)--(z);
    \draw[auxedge] (z)--(x3);
    \draw[auxedge] (z)--(x4);

\end{tikzpicture}

\vspace{2mm}
(b) The reduced graph
\end{minipage}

\caption{The reduction of a positive $4$-cycle.}
\label{fig:positive4-reduction}
\end{figure}
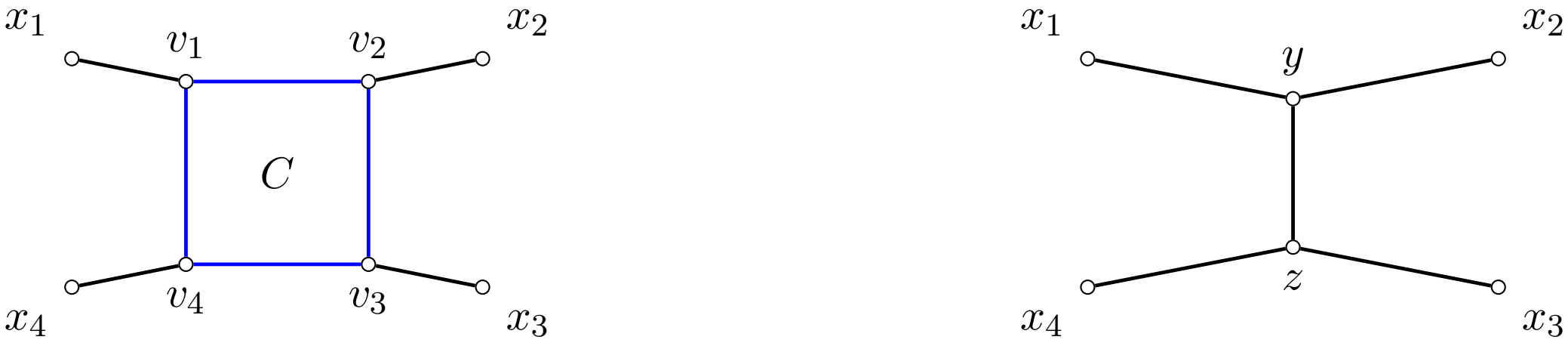

We claim that $\widehat{H}$ contains no copy of $\Kfourstar$. Each of the graphs $\widehat{H} - y$ and $\widehat{H} - z$ contains at most one triangle, because $\widehat{O}$ is triangle-free and the remaining new vertex has degree two in each graph. Consequently, any copy $\widehat{F}$ of $\Kfourstar$ must contain both $y$ and $z$, and neither of them can serve as the unique vertex of degree two in $\widehat{F}$, as deleting that vertex would leave both triangles of $\widehat{F}$ intact. All neighbors of $y$ and $z$ in $\widehat{H}$ must therefore belong to $\widehat{F}$. Replacing $y$ and $z$ in $\widehat{F}$ with the $4$-cycle $\widehat{C}$ yields a subgraph of $\widehat{G}$ with seven vertices. The retained vertices preserve their degrees from $\widehat{F}$, while the four restored vertices of $\widehat{C}$ all have degree three. Thus, any edges leaving this subgraph can only do so at the unique vertex of degree two in $\widehat{F}$. This contradicts the absence of a cut-vertex in $\widehat{G}$, given that $|V(\widehat{G})| \ge 12$. The same argument applies to the alternative pairing $\{23,41\}$.

Thus, $\widehat{H}$ contains no copy of $\Kfourstar$ and has $|V(\widehat{G})| - 2 \ge 10$ vertices. If $\widehat{H}$ is not circular $3$-colorable, a cubic member of $\mathcal{F}$ must form its entire component, forcing $\widehat{H}$ to be switching isomorphic to the Petersen graph $\Pet$.

In this case, the four vertices $x_i$ must be distinct, as any repetition would create a triangle in $\widehat{H}$. Furthermore, $x_2x_3 \notin E(\widehat{H})$, since such an edge would form a $4$-cycle together with $y$ and $z$. Let $w$ denote the unique common neighbor of $x_2$ and $x_3$ in the Petersen graph, with $w \notin \{y, z\}$. We then employ the alternative pairing by adding the edges $yx_2$, $yx_3$, $yz$, $zx_4$, and $zx_1$. By the same analysis, this new graph is connected and contains no copy of $\Kfourstar$. However, it contains the cycle $yx_2wx_3y$ and thus cannot be isomorphic to the Petersen graph. It must therefore be circular $3$-colorable, and the cyclic version of the preceding assignment extends its coloring to $\widehat{C}$. Consequently, $\widehat{G}$ contains no positive $4$-cycle.

Suppose next that $\widehat{C}$ is negative. By possible switching, we may assume that its cyclic edge signs are $+$, $+$, $+$, and $-$. Furthermore, no two non-adjacent vertices on $\widehat{C}$ share an external neighbor. If two non-adjacent vertices, say $v_1$ and $v_3$, share an external neighbor $x$, then the two paths along $\widehat{C}$ between $v_1$ and $v_3$ combine with $x$ to form two $4$-cycles, specifically $v_1v_2v_3xv_1$ and $v_3v_4v_1xv_3$. Because $\widehat{C}$ is negative, these two $4$-cycles have opposite signs, meaning one of them is positive. This contradicts the exclusion of positive $4$-cycles. Thus, the four external neighbors are pairwise distinct. Finally, at least one edge $x_ix_{i+1}$ must be absent, because otherwise the eight vertices comprising $\widehat{C}$ and its external neighbors form a cubic component of $\widehat{G}$, which contradicts the fact $|V(\widehat{G})|\geq 12$.

We first show that the lists $I(b_i)$ on $\widehat{C}$, where $b_i=\phi(x_i)$ if $v_ix_i$ is negative and $b_i=\phi(x_i)+3$ if $v_ix_i$ is positive, admit a proper list-coloring whenever there exists a color $t$ satisfying
\begin{equation}\label{eq:fourlocal}
    \dist(b_1, t) \le 1, \qquad \dist(b_2, t) \ge 2, \qquad \dist(b_3, b_4) \ge 2.
\end{equation}
By translating the color space so that $t = 0$, we first assign $0$ and $3$ to $v_1$ and $v_2$, respectively. If $b_3,b_4\ne3$, both $I(b_3)$ and $I(b_4)$ contain at least one of $1$ and $5$. If neither $(1,5)$ nor $(5,1)$ can be assigned to $(v_3,v_4)$, then both lists must contain the same one of these two colors and not the other. In this case, either $b_3,b_4\in\{1,2\}$ or $b_3,b_4\in\{4,5\}$, contradicting $\dist(b_3,b_4)\ge2$. Thus, one of the two assignments is available.

If $b_3 = 3$, we choose $\epsilon \in \{-1, 1\}$ such that $2\epsilon \in I(b_2)$, and assign the color tuple $(0, 2\epsilon, -2\epsilon, 0)$ to $(v_1, v_2, v_3, v_4)$.

If $b_4=3$, then $b_1\in\{5,0,1\}$, $b_2\in\{2,3,4\}$, and $b_3\in\{0,1,5\}$. If $b_1=5$, assign $(5,3,0,4)$ to $(v_1,v_2,v_3,v_4)$. Otherwise, assign $(1,3,0,2)$.

We now construct a graph $\widehat{H}'$. Each component of $\widehat{O}$ has at least two attachments to $\widehat{C}$, so $\widehat{O}$ has at most two components. We pair adjacent external neighbors, joining one pair by a path of length two and the other by an edge that is absent from $\widehat{O}$. We can choose the pairing so that $\widehat{H}'$ is connected. Otherwise, the two pairs lie in the two components of $\widehat{O}$, and using the other pairing joins these components; both possible direct edges of that pairing are absent from $\widehat{O}$. Denote the added path and edge by $x_1-y-x_2,~ e=x_3x_4$, respectively, and choose their signs to impose~\eqref{eq:fourlocal}. \Cref{fig:negative4-reduction} illustrates the reduction used for a negative $4$-cycle.

\begin{figure}[htbp]
\centering

\tikzset{
    vtx/.style={
        circle,
        draw=black,
        fill=white,
        inner sep=1.2pt,
        minimum size=2pt,
        font=\small
    },
    posedge/.style={draw=blue, line width=0.9pt},
    negedge/.style={draw=red, dashed, line width=0.9pt},
    auxedge/.style={draw=black, line width=0.9pt},
    region/.style={
        draw=gray!70,
        rounded corners=8pt,
        fill=gray!10,
        line width=0.8pt
    }
}

\begin{minipage}[t]{0.47\textwidth}
\centering
\begin{tikzpicture}[scale=1.0]

    \node[vtx] (x1) at (-1.8,1.0) {};
    \node[vtx] (x2) at (1.8,1.0) {};
    \node[vtx] (x3) at (1.8,-1.0) {};
    \node[vtx] (x4) at (-1.8,-1.0) {};

    \node[vtx] (v1) at (-0.8,0.8) {};
    \node[vtx] (v2) at (0.8,0.8) {};
    \node[vtx] (v3) at (0.8,-0.8) {};
    \node[vtx] (v4) at (-0.8,-0.8) {};

    \node[above left=2pt]  at (x1) {$x_1$};
    \node[above right=2pt] at (x2) {$x_2$};
    \node[below right=2pt] at (x3) {$x_3$};
    \node[below left=2pt]  at (x4) {$x_4$};

    \node[above=2pt] at (v1) {$v_1$};
    \node[above=2pt] at (v2) {$v_2$};
    \node[below=2pt] at (v3) {$v_3$};
    \node[below=2pt] at (v4) {$v_4$};

    \draw[posedge] (v1)--(v2);
    \draw[posedge] (v2)--(v3);
    \draw[posedge] (v3)--(v4);
    \draw[negedge] (v4)--(v1);

    \draw[auxedge] (v1)--(x1);
    \draw[auxedge] (v2)--(x2);
    \draw[auxedge] (v3)--(x3);
    \draw[auxedge] (v4)--(x4);

    \node at (0,0) {$C$};

\end{tikzpicture}

\vspace{2mm}
(a) The original graph
\end{minipage}
\hfill
\begin{minipage}[t]{0.47\textwidth}
\centering
\begin{tikzpicture}[scale=1.0]

    \node[vtx] (x1) at (-1.8,0.9) {};
    \node[vtx] (x2) at (1.8,0.9) {};
    \node[vtx] (x3) at (1.2,-0.9) {};
    \node[vtx] (x4) at (-1.2,-0.9) {};

    \node[vtx] (y) at (0,0.9) {};

    \node[above left=2pt] at (x1) {$x_1$};
    \node[above right=2pt] at (x2) {$x_2$};
    \node[below right=2pt] at (x3) {$x_3$};
    \node[below left=2pt] at (x4) {$x_4$};
    \node[above=2pt] at (y) {$y$};

    \draw[auxedge] (x1)--(y);
    \draw[auxedge] (y)--(x2);

    \draw[auxedge] (x4)--(x3);
    \node at (0,-0.55) {$e$};

\end{tikzpicture}

\vspace{2mm}
(b) The reduced graph $H'$
\end{minipage}

\caption{The reduction of a negative $4$-cycle.}
\label{fig:negative4-reduction}
\end{figure}
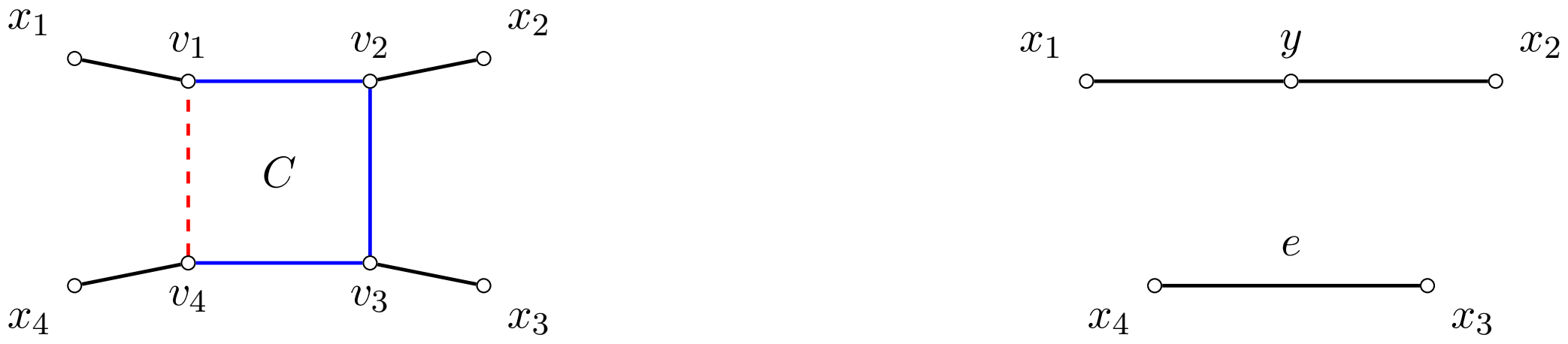

If $\widehat{H}'$ is circular $3$-colorable, then $\widehat{G}$ is circular $3$-colorable by the statement before. Thus we suppose that $\widehat{H}'$ is not circular $3$-colorable. Since $\widehat{H}'$ is connected and has a vertex of degree two, it cannot contain a cubic member of $\mathcal F$. By minimality, $\widehat{H}'$ must therefore contain a copy $\widehat{F}$ of $\Kfourstar$. By the same argument as above, $y\notin V(F)$, since otherwise $H'=F$. Since $\widehat{O}$ is triangle-free, both triangles of $\widehat{F}$ must contain $e$, which is therefore their common edge.

The subgraph $\widehat{F}-e$ contains a path from $x_3$ to $x_4$ in $\widehat{O}$. If $\widehat{O}$ had two components, the connected pairing would place $x_3$ and $x_4$ in different components, a contradiction. Thus, $\widehat{O}$ is connected. Since $y\notin V(\widehat{F})$, at most one of $x_1,x_2$ belongs to $\widehat{F}$, and any such vertex must be the unique vertex of degree two in $\widehat{F}$. By reversing the cyclic order and switching as above if necessary, we may assume that $x_1\notin V(\widehat{F})$.

Now replace the added path and edge with $x_2-y'-x_3$ and $x_4x_1$, respectively. Choose the signs of the new edges so that every circular $3$-coloring of the resulting graph satisfies the cyclic version of~\eqref{eq:fourlocal}. Since $e$ is the common edge of the two triangles of $\widehat{F}$, either endpoint can be chosen in~\Cref{lem:safe}. We choose $x_4$. Since $x_4$ has degree three in $\widehat{F}$, all its neighbors in $\widehat{H}'$ belong to $\widehat{F}$. As $x_1\notin V(\widehat{F})$, $x_1x_4\notin E(\widehat{O})$, and $x_1,x_4$ have no common neighbor in $\widehat{O}$, since any such neighbor would belong to $\widehat{F}$ and already have degree three there. Thus, adding $x_4x_1$ creates neither a parallel edge nor a triangle. The two neighbors of $x_3$ in $\widehat{F}-e$ have degree three in $\widehat{F}$, whereas $x_2$ is outside $\widehat{F}$ or is its vertex of degree two. Hence, $x_2x_3\notin E(\widehat{O})$, and $y'$ lies on no triangle.

The new graph is connected and triangle-free, and has a vertex of degree two. Thus, it contains no member of $\mathcal F$ and is circular $3$-colorable by minimality. The corresponding cyclic version of~\eqref{eq:fourlocal} then extends this coloring to $\widehat{C}$, a contradiction.
\end{proof}

\subsection[Excluding 5-cycles]{Excluding $5$-cycles}

\begin{proposition}\label[proposition]{prop:five}
The graph $\widehat{G}$ contains no $5$-cycle.
\end{proposition}
\begin{proof}
Suppose, for a contradiction, that $\widehat{G}$ contains a $5$-cycle $\widehat{C}=v_0v_1\cdots v_4v_0$. Let $x_i$ be the neighbor of $v_i$ outside $\widehat{C}$. Put $X=\{x_0,\ldots,x_4\}$ and $\widehat{O}=\widehat{G}-V(\widehat{C})$. Since $\widehat{G}$ has no triangles or $4$-cycles, the vertices $x_i$ are pairwise distinct, and $x_ix_{i+1}\notin E(\widehat{O})~(i\in\Z_5)$.

We first describe the structure of $\widehat{O}$ when $|V(\widehat{G})|=12$. Suppose that $V(\widehat{O})\setminus X=\{u,v\}$. If $uv\in E(\widehat{O})$, then each of $u,v$ has two neighbors in $X$, and no vertex of $X$ is adjacent to both since $\widehat{G}$ is triangle free. Hence, the degrees of the vertices in $\widehat{O}[X]$ are $2,1,1,1,1$, so $\widehat{O}[X]$ consists of a three-vertex path and a disjoint edge. The two ends of this edge have neighbors in $\{u,v\}$. If these neighbors are the same, there is a triangle; otherwise, there is a $4$-cycle, a contradiction. Thus, $uv\notin E(\widehat{O})$. The neighborhoods of $u$ and $v$ in $X$ now each have size three and intersect in exactly one vertex, since two common neighbors would give a $4$-cycle. Each of the other four vertices of $X$ is adjacent to exactly one of $u,v$. It follows that
\begin{equation}\label{eq:sevenoutside}
    \widehat{O}[X]\text{ consists of two disjoint edges and an isolated vertex, and }\widehat{O}\text{ is connected}.
\end{equation}

\noindent
\textbf{Case 1}. \emph{$C$ is positive.}

By possible switching, we assume that all edges of $\widehat{C}$ are positive. For a circular $3$-coloring of $\widehat{O}$, let $b_i=\phi(x_i)$ if $v_ix_i$ is negative, and $b_i=\phi(x_i)+3$ if $v_ix_i$ is positive. We first show that this coloring extends to $\widehat{C}$ whenever there is a color $t$ such that
\begin{equation}\label{eq:fivepositive}
    \dist(b_0,t)\le1,\quad
    \dist(b_1,t)\ge2,\quad
    \dist(b_2,t)\le1,\quad
    \dist(b_3,b_4)\ge2.
\end{equation}
Without loss of generality we assume that $t=0$. If $b_3\ne 0$ and $b_4\ne0$, then we choose distinct colors $r,s$ from $I(b_3)\cap\{2,4\}$ and $I(b_4)\cap\{2,4\}$. Both sets are nonempty, and they cannot be the same singleton, since $\dist(b_3,b_4)\ge2$. Thus, the assignment $(0,3,0,r,s)$ colors $\widehat{C}$.

If $b_3=0$, then $b_4\in\{2,3,4\}$. Choose $\epsilon\in\{-1,1\}\cap I(b_2)$ and $r\in I(b_4)\cap\{3-\epsilon,3\}$. Both choices are possible, and $(0,3,\epsilon,-\epsilon,r)$ colors $\widehat{C}$. The case $b_4=0$ follows by reflecting the cycle.

For each $i\in\Z_5$, let $\widehat{H_i^+}$ be a graph obtained from $\widehat{O}$ by adding a new vertex $y$ adjacent to $x_i,x_{i+1},x_{i+2}$, and adding the edge $x_{i+3}x_{i+4}$. Choose the signs of these new edges so that the cyclic version of~\eqref{eq:fivepositive} holds. The construction of $\widehat{H_i^+}$ is illustrated in~\Cref{fig:positive5-reduction} for $i=0$. The graph $\widehat{H_i^+}$ is simple and cubic, and has $|V(\widehat{G})|-4$ vertices. Every circular $3$-coloring of $\widehat{H_i^+}$ extends to $\widehat{G}$.

\newcommand{\smallsub}[1]{%
    \raisebox{-0.25ex}{\scalebox{0.6}{$#1$}}%
}

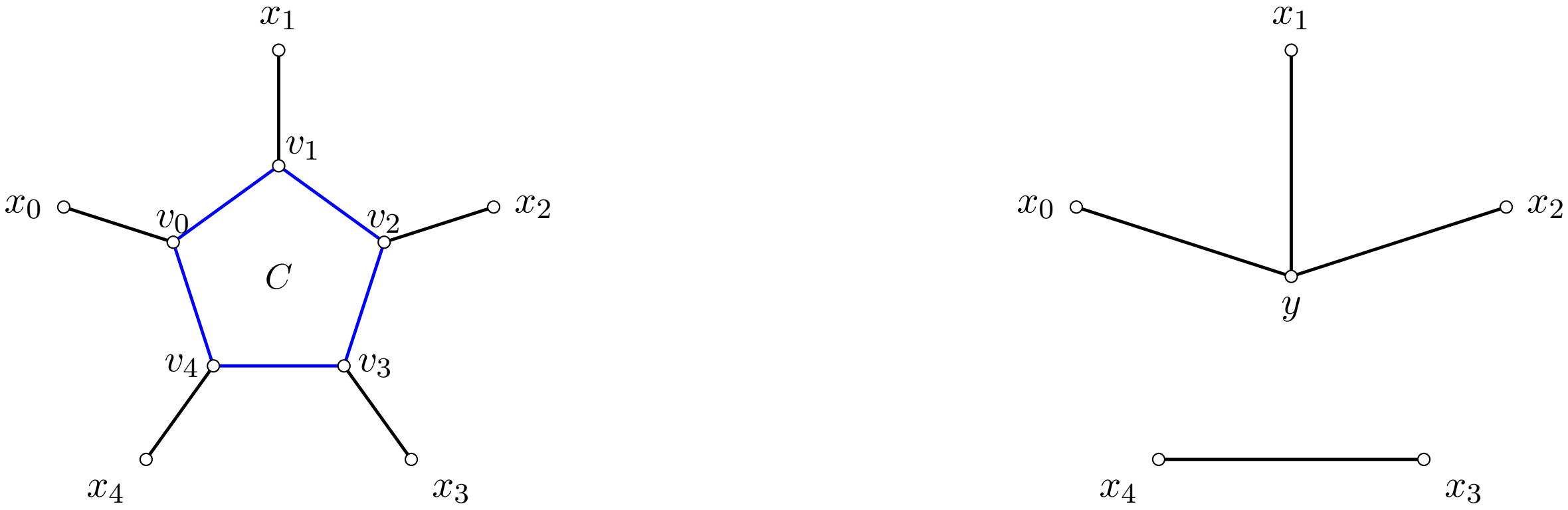
\begin{figure}[htbp]
\centering

\tikzset{
    vtx/.style={
        circle,
        draw=black,
        fill=white,
        inner sep=1.2pt,
        minimum size=2pt,
        font=\small
    },
    posedge/.style={draw=blue, line width=0.9pt},
    auxedge/.style={draw=black, line width=0.9pt}
}

\begin{minipage}[t]{0.4\textwidth}
\centering
\begin{tikzpicture}[scale=1.0]

    \coordinate (v0) at (-1.05,0.34);
    \coordinate (v1) at (0,1.10);
    \coordinate (v2) at (1.05,0.34);
    \coordinate (v3) at (0.65,-0.89);
    \coordinate (v4) at (-0.65,-0.89);

    \coordinate (x0) at (-2.14,0.69);
    \coordinate (x1) at (0,2.25);
    \coordinate (x2) at (2.14,0.69);
    \coordinate (x3) at (1.32,-1.82);
    \coordinate (x4) at (-1.32,-1.82);

    \draw[posedge]
        (v0)--(v1)--(v2)--(v3)--(v4)--cycle;

    \draw[auxedge] (v0)--(x0);
    \draw[auxedge] (v1)--(x1);
    \draw[auxedge] (v2)--(x2);
    \draw[auxedge] (v3)--(x3);
    \draw[auxedge] (v4)--(x4);

    \foreach \v in {v0,v1,v2,v3,v4,x0,x1,x2,x3,x4}
        \node[vtx] at (\v) {};

    \node[above=-1.2pt] at (v0) {$v_0$};
    \node[above right=-2pt] at (v1) {$v_1$};
    \node[above=-1.2pt] at (v2) {$v_2$};
    \node[right=0pt] at (v3) {$v_3$};
    \node[left=0pt] at (v4) {$v_4$};

    \node[left=2pt] at (x0) {$x_0$};
    \node[above=2pt] at (x1) {$x_1$};
    \node[right=2pt] at (x2) {$x_2$};
    \node[below right=2pt] at (x3) {$x_3$};
    \node[below left=2pt] at (x4) {$x_4$};

    \node[font=\small] at (0,0) {$C$};

\end{tikzpicture}

\vspace{2mm}
(a) The original graph
\end{minipage}
\hfill
\begin{minipage}[t]{0.4\textwidth}
\centering
\begin{tikzpicture}[scale=1.0]

    \coordinate (x0) at (-2.14,0.69);
    \coordinate (x1) at (0,2.25);
    \coordinate (x2) at (2.14,0.69);
    \coordinate (x3) at (1.32,-1.82);
    \coordinate (x4) at (-1.32,-1.82);

    \coordinate (y) at (0,0);

    \draw[auxedge] (y)--(x0);
    \draw[auxedge] (y)--(x1);
    \draw[auxedge] (y)--(x2);
    \draw[auxedge] (x3)--(x4);

    \foreach \v in {x0,x1,x2,x3,x4,y}
        \node[vtx] at (\v) {};

    \node[left=2pt] at (x0) {$x_0$};
    \node[above=2pt] at (x1) {$x_1$};
    \node[right=2pt] at (x2) {$x_2$};
    \node[below right=2pt] at (x3) {$x_3$};
    \node[below left=2pt] at (x4) {$x_4$};
    \node[below=2pt] at (y) {$y$};

\end{tikzpicture}

\vspace{2mm}
(b) The reduced graph $H_0^+$
\end{minipage}

\caption{The reduction of a positive $5$-cycle.}
\label{fig:positive5-reduction}

\end{figure}

We claim that at most one of these five graphs $\widehat{H_i^+}$'s is disconnected. Indeed, if $\widehat{O}$ has two components, then one contains exactly two vertices of $X$, and the other contains the remaining three. The graph $\widehat{H_i^+}$ is disconnected only when $x_i,x_{i+1},x_{i+2}$ lie in one component of $\widehat{O}$, while $x_{i+3},x_{i+4}$ lie in the other. This occurs for at most one choice of $i$. Moreover, $\widehat{H_i^+}$ has at most two triangles, and no two of them share an edge. Since $\widehat{O}$ is triangle-free, the only possible triangle containing $y$ is $yx_ix_{i+2}$. Any other triangle must contain the added edge $x_{i+3}x_{i+4}$. Its endpoints have at most one common neighbor in $\widehat{O}$, since two common neighbors would give a $4$-cycle. Thus, $\widehat{H_i^+}$ contains no copy of $\Kfourstar$.

If $|V(\widehat{G})|\ge 16$, then a connected $\widehat{H_i^+}$ has at least $12$ vertices. It contains no cubic member of $\mathcal F$, and hence is circular $3$-colorable.

Suppose that $|V(\widehat{G})|=14$. Since at most one of the five graphs $\widehat{H_i^+}$ is disconnected, we may choose two consecutive indices such that both corresponding graphs are connected. By relabeling, we may assume that $\widehat{H_0^+}$ and $\widehat{H_1^+}$ are connected. Note that both graphs have ten vertices. If $\widehat{H_0^+}$ is circular $3$-colorable, its coloring extends to $\widehat{G}$. Thus, we may assume that $\widehat{H_0^+}$ is not circular $3$-colorable. Since it is connected and contains no copy of $\Kfourstar$, it must be switching isomorphic to the Petersen graph $\Pet$.

Note that the vertices $x_2,x_3$ are nonadjacent in $\widehat{H_0^+}$. Let $w$ be their unique common neighbor in the Petersen graph. If $w\ne x_4$, then $\widehat{H_1^+}$ contains the $4$-cycle $yx_2wx_3$. If $w=x_4$, then $x_2x_4\in E(\widehat{O})$. If $x_1x_3\in E(\widehat{O})$, then $\widehat{H_1^+}$ contains the triangle $yx_1x_3$. Otherwise, $x_1,x_3$ are nonadjacent in $\widehat{H_0^+}$. Let $w'$ be their unique common neighbor in the Petersen graph. We cannot have $w'=x_4$, since this would give the $4$-cycle $yx_1x_4x_2$ in $\widehat{H_0^+}$. Hence, $\widehat{H_1^+}$ contains the $4$-cycle $yx_1w'x_3$. In every case, $\widehat{H_1^+}$ contains a triangle or a $4$-cycle, so it cannot be switching isomorphic to the Petersen graph. Since $\widehat{H_1^+}$ is connected and contains no copy of $\Kfourstar$, it must be circular $3$-colorable. And its coloring extends to $\widehat{G}$, a contradiction.

It remains to consider $|V(\widehat{G})|=12$. By~\eqref{eq:sevenoutside}, $\widehat{O}[X]$ consists of two disjoint edges and an isolated vertex. Thus, exactly two indices $i$ satisfy $x_ix_{i+2}\in E(\widehat{O})$. The neighborhoods of $u$ and $v$ in $X$ give six distinct pairs of vertices in $X$ having a common neighbor in $\widehat{O}$. Since $\widehat{O}$ is triangle-free, neither of the two edges of $\widehat{O}[X]$ can be among these pairs. Among the five nonconsecutive pairs of vertices in $X$, two are edges of $\widehat{O}[X]$. Neither of these two pairs can have a common neighbor in $\widehat{O}$, since $\widehat{O}$ is triangle-free. Hence, at most three of the six pairs with a common neighbor in $\widehat{O}$ are nonconsecutive. Therefore, at least three are consecutive. It follows that there are at least three indices $i$ for which $x_{i+3}$ and $x_{i+4}$ have a common neighbor in $\widehat{O}$. Therefore, for some $i$, exactly one of the following holds: $x_ix_{i+2}\in E(\widehat{O})$, or $x_{i+3}$ and $x_{i+4}$ have a common neighbor in $\widehat{O}$. By the description of the possible triangles in $\widehat{H_i^+}$, this graph has exactly one triangle. Since $\widehat{H_i^+}$ is connected and cubic, it is not one of the three cubic members of $\mathcal F$ of order eight. Hence, it is circular $3$-colorable, and its coloring extends to $\widehat{G}$, a contradiction.

\smallskip
\noindent
\textbf{Case 2}. \emph{$\widehat{C}$ is negative.}

For each $i$, by switching, we may assume that the four edges of $\widehat{C}$ along the path $v_{i-2}v_{i-1}v_iv_{i+1}v_{i+2}$ are all positive. Since $\widehat{C}$ is negative, the remaining edge $v_{i+2}v_{i-2}$ is negative. Let $p_i,q_i$ be the neighbors of $x_i$ other than $v_i$. Delete $\widehat{C}$, suppress $x_i$ as in~\Cref{lem:local}, and add two new vertices $y,z$ and the edges $yx_{i-2},~yx_{i+2},~ yz,~ zx_{i-1},~ zx_{i+1}$. Make $yz$ positive. Choose the signs of the other four edges so that every circular $3$-coloring $\phi$ of the resulting graph satisfies $\phi(y)\in I(b_{i-2})\cap I(b_{i+2}),~\phi(z)\in I(b_{i-1})\cap I(b_{i+1})$, where $b_j=\phi(x_j)$ if $v_jx_j$ is negative and $b_j=\phi(x_j)+3$ if $v_jx_j$ is positive. Denote the resulting graph by $\widehat{H_i^-}$. The construction of $\widehat{H_i^-}$ is illustrated in~\Cref{fig:negative5-reduction}.

\begin{figure}[htbp]
\centering

\tikzset{
    vtx/.style={
        circle,
        draw=black,
        fill=white,
        inner sep=1.2pt,
        minimum size=2pt,
        font=\small
    },
    posedge/.style={draw=blue, line width=0.9pt},
    negedge/.style={draw=red, dashed, line width=0.9pt},
    auxedge/.style={draw=black, line width=0.9pt},
    virtualedge/.style={draw=black, densely dotted, line width=0.9pt}
}

\begin{minipage}[t]{0.47\textwidth}
\centering
\begin{tikzpicture}[scale=1.0]

    \coordinate (vm2) at (-0.80,-0.65);
    \coordinate (vm1) at (-1.05,0.55);
    \coordinate (v0)  at (0,1.25);
    \coordinate (vp1) at (1.05,0.55);
    \coordinate (vp2) at (0.80,-0.65);

    \coordinate (xm2) at (-1.80,-1.25);
    \coordinate (xm1) at (-2.00,0.90);
    \coordinate (xi)  at (0,2.15);
    \coordinate (xp1) at (2.00,0.90);
    \coordinate (xp2) at (1.80,-1.25);

    \coordinate (pi) at (-0.70,3.05);
    \coordinate (qi) at (0.70,3.05);

    \draw[posedge] (vm2)--(vm1);
    \draw[posedge] (vm1)--(v0);
    \draw[posedge] (v0)--(vp1);
    \draw[posedge] (vp1)--(vp2);

    \draw[negedge] (vp2)--(vm2);

    \draw[auxedge] (vm2)--(xm2);
    \draw[auxedge] (vm1)--(xm1);
    \draw[auxedge] (v0)--(xi);
    \draw[auxedge] (vp1)--(xp1);
    \draw[auxedge] (vp2)--(xp2);

    \draw[auxedge] (xi)--(pi);
    \draw[auxedge] (xi)--(qi);

    \foreach \v in {vm2,vm1,v0,vp1,vp2,xm2,xm1,xi,xp1,xp2,pi,qi}
        \node[vtx] at (\v) {};

    \node[below=2pt] at (vm2) {$v_{i-2}$};
    \node[above=1pt] at (vm1) {$v_{i-1}$};
    \node[above right=0pt] at (v0) {$v_i$};
    \node[above=1pt] at (vp1) {$v_{i+1}$};
    \node[below=2pt] at (vp2) {$v_{i+2}$};

    \node[below left=2pt] at (xm2) {$x_{i-2}$};
    \node[left=2pt] at (xm1) {$x_{i-1}$};
    \node[right=2pt] at (xi) {$x_i$};
    \node[right=2pt] at (xp1) {$x_{i+1}$};
    \node[below right=2pt] at (xp2) {$x_{i+2}$};

    \node[above left=2pt] at (pi) {$p_i$};
    \node[above right=2pt] at (qi) {$q_i$};

\end{tikzpicture}

\vspace{2mm}
(a) The original graph
\end{minipage}
\hfill
\begin{minipage}[t]{0.47\textwidth}
\centering
\begin{tikzpicture}[scale=1.0]

    \coordinate (xm2) at (-1.80,-1.25);
    \coordinate (xm1) at (-2.00,0.90);
    \coordinate (xp1) at (2.00,0.90);
    \coordinate (xp2) at (1.80,-1.25);

    \coordinate (z) at (0,0.45);
    \coordinate (y) at (0,-0.65);

    \coordinate (pi) at (-0.70,3.05);
    \coordinate (qi) at (0.70,3.05);

    \draw[auxedge] (z)--(xm1);
    \draw[auxedge] (z)--(xp1);

    \draw[posedge] (z)--(y);

    \draw[auxedge] (y)--(xm2);
    \draw[auxedge] (y)--(xp2);

    \draw[virtualedge] (pi)--(qi);

    \foreach \v in {xm2,xm1,xp1,xp2,z,y,pi,qi}
        \node[vtx] at (\v) {};

    \node[below left=2pt] at (xm2) {$x_{i-2}$};
    \node[left=2pt] at (xm1) {$x_{i-1}$};
    \node[right=2pt] at (xp1) {$x_{i+1}$};
    \node[below right=2pt] at (xp2) {$x_{i+2}$};

    \node[above=2pt] at (z) {$z$};
    \node[below=2pt] at (y) {$y$};

    \node[above left=2pt] at (pi) {$p_i$};
    \node[above right=2pt] at (qi) {$q_i$};

\end{tikzpicture}

\vspace{2mm}
(b) The reduced graph $H_i^-$
\end{minipage}

\caption{The reduction of a negative $5$-cycle.}
\label{fig:negative5-reduction}
\end{figure}
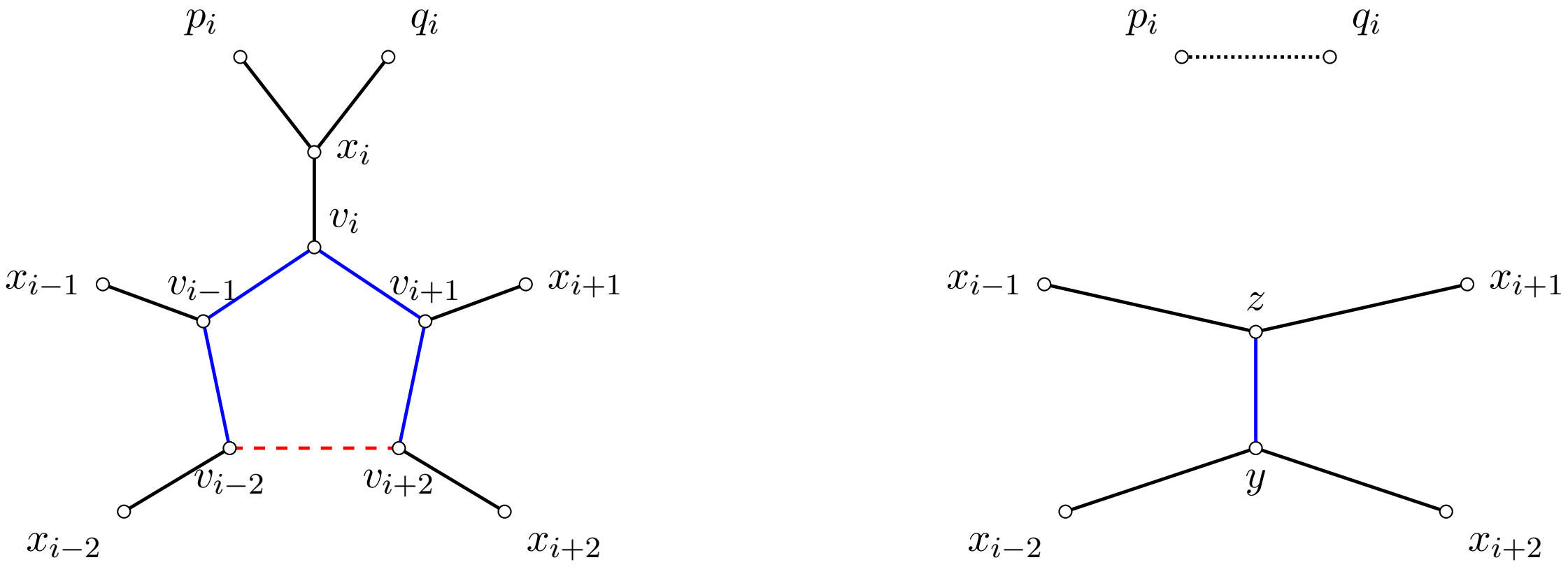

The graph $\widehat{H_i^-}$ is simple and cubic, and has $|V(\widehat{G})|-4$ vertices. Suppressing $x_i$ preserves the degrees of the remaining vertices and creates no parallel edge, since $\widehat{G}$ is triangle free. Each of the four remaining vertices $x_{i-2},x_{i-1},x_{i+1},x_{i+2}$ has degree two in $\widehat{O}$ and receives one new edge to $y$ or $z$. Thus, $\widehat{H_i^-}$ is cubic. Moreover, suppressing $x_i$ preserves each component of $\widehat{O}$. Since each component of $\widehat{O}$ contains at least two vertices of $X$, each component after the suppression contains at least one of $x_{i-2},x_{i-1},x_{i+1},x_{i+2}$. The added edges connect these four vertices through $y$ and $z$. Hence $\widehat{H_i^-}$ is connected.

Let $\phi$ be a circular $3$-coloring of $\widehat{H_i^-}$. By the construction and~\Cref{lem:local}, at least two consecutive colors remain available for $x_i$, and hence there is a consecutive four-element sublist $L_i$ at $v_i$. Choose $a\in L_i$ such that $\dist(a,\phi(z))\ge2$. Then $\bigl(\phi(y),\phi(z),a,\phi(z),\phi(y)\bigr)$ colors the path $v_{i-2}v_{i-1}v_iv_{i+1}v_{i+2}$. We can then choose a compatible color for $x_i$. Thus, every circular $3$-coloring of $\widehat{H_i^-}$ extends to $\widehat{G}$.

The graph obtained from $\widehat{O}$ by suppressing $x_i$ is triangle-free, since any triangle in it would give a triangle or a $4$-cycle in $\widehat{G}$. The only possible triangles in $\widehat{H_i^-}$ are the triangle $zx_{i-1}x_{i+1}$, which occurs when $x_{i-1}x_{i+1}\in E(\widehat{O})$, and the triangle $yx_{i-2}x_{i+2}$, which occurs when both $x_{i-2}x_i$ and $x_ix_{i+2}$ belong to $E(\widehat{O})$. These two triangles are vertex-disjoint. In particular, $\widehat{H_i^-}$ contains no $\Kfourstar$.

By~\eqref{eq:sevenoutside}, when $|V(\widehat{G})|=12$, the graph $\widehat{O}[X]$ has two edges. More generally, if $\widehat{O}[X]$ contains an edge, then at least one of the pairs $x_{j-1},x_{j+1}$ is adjacent in $\widehat{O}$. On the other hand, not all five such pairs can be adjacent. Otherwise, $X$ would induce a $5$-cycle in $\widehat{O}$, and each vertex of $X$ would have all its neighbors in $V(\widehat{C})\cup X$, contradicting the connectedness of $\widehat{G}$ and the fact that $V(\widehat{O})\setminus X$ is nonempty. Thus, whenever $\widehat{O}[X]$ contains an edge, there is an index $i$ such that $x_{i-1}x_{i+1}\in E(\widehat{O})$, but at least one of $x_{i-2}x_i$ and $x_ix_{i+2}$ is not in $E(\widehat{O})$. For this choice of $i$, $\widehat{H_i^-}$ has exactly one triangle.

If $|V(\widehat{G})|\ge16$, every $\widehat{H_i^-}$ is colorable. If $|V(\widehat{G})|=12$, then~\eqref{eq:sevenoutside} shows that $\widehat{O}[X]$ contains an edge. By the preceding argument, we can choose an eight-vertex $\widehat{H_i^-}$ with exactly one triangle. Similarly, if $|V(\widehat{G})|=14$ and $\widehat{O}[X]$ contains an edge, we can choose a ten-vertex $\widehat{H_i^-}$ with exactly one triangle. In both cases, the chosen graph is not a member of $\mathcal F$, and hence is colorable.

Finally, suppose that $|V(\widehat{G})|=14$ and $X$ is independent. Put $R=V(\widehat{O})\setminus X$, so $|R|=4$. Each vertex of $X$ has two neighbors in $R$, giving ten edges between $X$ and $R$. Since every vertex of $R$ has degree three, $\widehat{O}[R]$ has exactly one edge, say $h$.

For each $i$, suppressing $x_i$ gives a virtual edge $e_i$ joining its two neighbors in $R$. The five edges $e_0,\ldots,e_4$ are pairwise distinct, and none of them is $h$, since otherwise $\widehat{G}$ would contain a triangle or a $4$-cycle. Thus, the six edges $h,e_0,\ldots,e_4$ are precisely the edges of $K_4$: $\{h,e_0,\ldots,e_4\}=E(K_4)$. Choose $e_i$ sharing an endpoint with $h$, and let $e_k$ be the third edge of the triangle containing $h$ and $e_i$. The edges $h$ and $e_i$ remain in $\widehat{H_i^-}$, while $e_k$ is replaced by a path of length two through $x_k$. Together, they form a $4$-cycle. Since $\widehat{H_i^-}$ is connected and cubic, has ten vertices, and contains no $\Kfourstar$, it must be the Petersen graph if it is not circular $3$-colorable. This is impossible, since the Petersen graph contains no $4$-cycle. Hence, $\widehat{H_i^-}$ is circular $3$-colorable, and its coloring extends to $\widehat{G}$, a contradiction.
\end{proof}

\subsection[Excluding positive $6$-cycles]{Excluding positive $6$-cycles}\label{sec:positive-six}

\begin{proposition}\label[proposition]{prop:positive6}
The graph $\widehat{G}$ has no positive $6$-cycle.
\end{proposition}

\begin{proof}
Suppose, for a contradiction, that $\widehat{G}$ contains a positive $6$-cycle $\widehat{C}=v_0v_1\cdots v_5v_0$. By possible switching, we may assume that all its edges are positive. Let $u_i$ be the neighbor of $v_i$ outside $\widehat{C}$. Since the girth of $\widehat{G}$ is at least $6$, these vertices are pairwise distinct, and the only possible edges among them are $u_iu_{i+3}$ for some $i\in \{0,1,\ldots, 5\}$.

Let $\widehat{H_0}$ be obtained from $\widehat{G}-V(\widehat{C})$ by adding the matching $M_0=\{u_0u_1,u_2u_3,u_4u_5\}$. Choose the signs of the added edges so that the corresponding list centers satisfy $\dist(b_{2j},b_{2j+1})\ge2$ for $j=0,1,2$; that is, take $u_{2j}u_{2j+1}$ to be positive if $v_{2j}u_{2j}$ and $v_{2j+1}u_{2j+1}$ have the same sign, and negative otherwise. The construction of $\widehat{H_0}$ is illustrated in~\Cref{fig:positive6-reduction}. The graph $\widehat{H_0}$ is simple and cubic. By~\Cref{lem:sixlist}, every circular $3$-coloring of $\widehat{H_0}$ extends to $\widehat{G}$. Thus, by the minimality of $\widehat{G}$, $\widehat{H_0}$ contains a subgraph $\widehat{F}$ that is switching isomorphic to a member of $\F$.

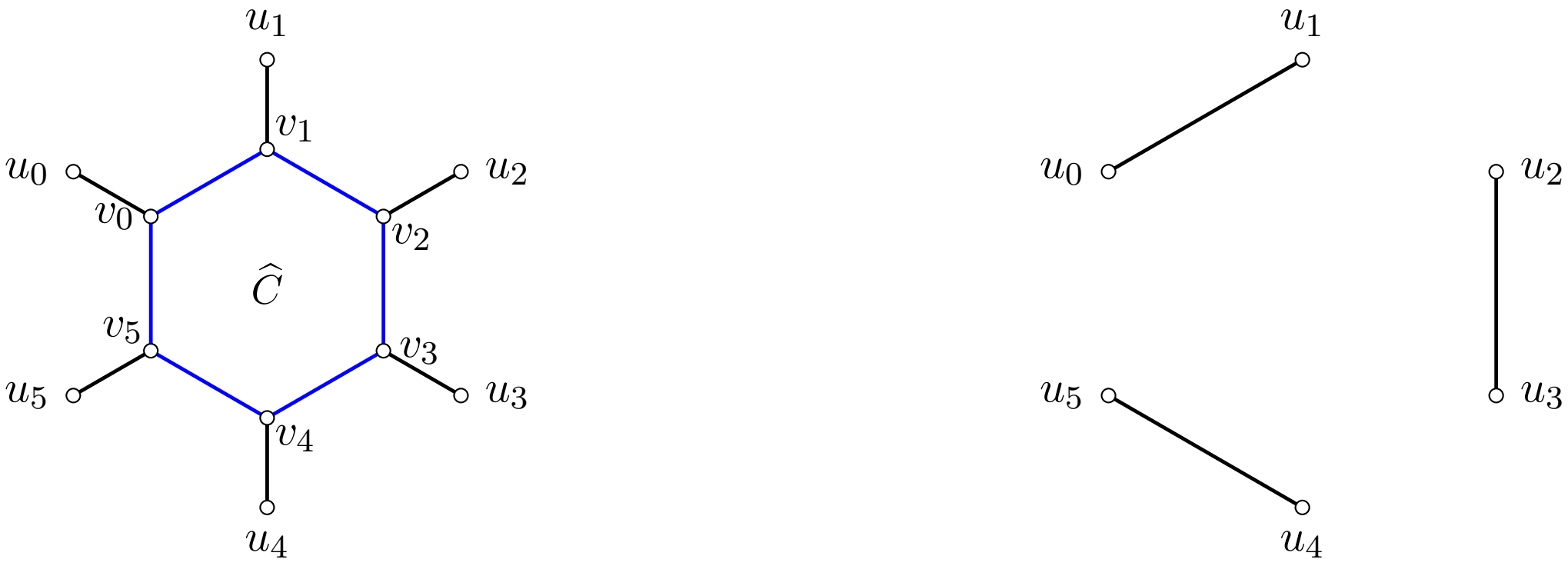
\begin{figure}[htbp]
\centering

\tikzset{
    vtx/.style={
        circle,
        draw=black,
        fill=white,
        inner sep=1.2pt,
        minimum size=2pt,
        font=\small
    },
    posedge/.style={draw=blue, line width=0.9pt},
    auxedge/.style={draw=black, line width=0.9pt}
}

\begin{minipage}[t]{0.47\textwidth}
\centering
\begin{tikzpicture}[scale=0.7]
    \def\r{1.65}
    \def\R{2.75}

    \foreach \i/\ang in {
        0/150, 1/90, 2/30, 3/-30, 4/-90, 5/-150
    }{
        \coordinate (v\i) at (\ang:\r);
        \coordinate (u\i) at (\ang:\R);
    }

    \draw[posedge] (v0)--(v1)--(v2)--(v3)--(v4)--(v5)--cycle;

    \draw[auxedge] (v0)--(u0);
    \draw[auxedge] (v1)--(u1);
    \draw[auxedge] (v2)--(u2);
    \draw[auxedge] (v3)--(u3);
    \draw[auxedge] (v4)--(u4);
    \draw[auxedge] (v5)--(u5);

    \foreach \v in {v0,v1,v2,v3,v4,v5,u0,u1,u2,u3,u4,u5}
        \node[vtx] at (\v) {};

    \node[left=0pt]       at (v0) {$v_0$};
    \node[above right=-2pt]      at (v1) {$v_1$};
    \node[below right=-2pt]      at (v2) {$v_2$};
    \node[right=0pt]      at (v3) {$v_3$};
    \node[below right=-2pt]      at (v4) {$v_4$};
    \node[above left=-2pt]       at (v5) {$v_5$};

    \node[left=2pt]       at (u0) {$u_0$};
    \node[above=2pt]      at (u1) {$u_1$};
    \node[right=2pt]      at (u2) {$u_2$};
    \node[right=2pt]      at (u3) {$u_3$};
    \node[below=2pt]      at (u4) {$u_4$};
    \node[left=2pt]       at (u5) {$u_5$};

    \node[font=\small] at (0,0) {$\widehat{C}$};

\end{tikzpicture}

\vspace{2mm}
(a) The original graph
\end{minipage}
\hfill
\begin{minipage}[t]{0.47\textwidth}
\centering
\begin{tikzpicture}[scale=0.7]
    \def\R{2.75}

    \foreach \i/\ang in {
        0/150, 1/90, 2/30, 3/-30, 4/-90, 5/-150
    }{
        \coordinate (u\i) at (\ang:\R);
    }

    \draw[auxedge] (u0)--(u1);
    \draw[auxedge] (u2)--(u3);
    \draw[auxedge] (u4)--(u5);

    \foreach \v in {u0,u1,u2,u3,u4,u5}
        \node[vtx] at (\v) {};

    \node[left=2pt]       at (u0) {$u_0$};
    \node[above=2pt]      at (u1) {$u_1$};
    \node[right=2pt]      at (u2) {$u_2$};
    \node[right=2pt]      at (u3) {$u_3$};
    \node[below=2pt]      at (u4) {$u_4$};
    \node[left=2pt]       at (u5) {$u_5$};

\end{tikzpicture}

\vspace{2mm}
(b) The reduced graph $H_0$
\end{minipage}

\caption{The reduction of a positive $6$-cycle.}
\label{fig:positive6-reduction}

\end{figure}

For each cycle $C_0$ in $\widehat{F}$, replace every edge of $C_0\cap M_0$ by its corresponding path through $\widehat{C}$. Each replacement increases the length by two, so the resulting cycle in $\widehat{G}$ has length $|C_0|+2|E(C_0)\cap M_0|$. Since $\widehat{G}$ has girth at least six, we obtain $|C_0|+2|E(C_0)\cap M_0|\ge6$. Since $M_0$ is a matching, a triangle contains at most one edge of $M_0$. The above inequality therefore shows that $\widehat{F}$ contains no triangle. Thus, $\widehat{F}$ is switching isomorphic to $\Cube$ or $\Pet$.

Suppose first that $\widehat{F}=\Pet$. The inequality above implies that every $5$-cycle of $\widehat{F}$ contains at least one edge of $M_0$. Since $\widehat{F}$ has twelve $5$-cycles and each edge belongs to four of them, while $M_0$ has three edges, it follows that all three edges of $M_0$ belong to $\widehat{F}$ and each $5$-cycle contains exactly one of them. Moreover, every path of length three in the Petersen graph lies in a $5$-cycle. Hence, no edge joins the endpoints of two distinct edges of $M_0$, as otherwise a $5$-cycle would contain two edges of $M_0$. Thus, $M_0$ is an induced matching. Let $U$ be the set of the six endpoints of $M_0$, and let $R=V(\widehat{F})\setminus U$. Since $M_0$ is an induced matching, $U$ is independent in $\widehat{F}-M_0$, and each vertex of $U$ has two neighbors in $R$. These six pairs of neighbors are distinct, since otherwise $\widehat{F}$ would contain a $4$-cycle. As $|R|=4$, they are exactly the six two-element subsets of $R$. Thus, every vertex of $R$ has three neighbors in $U$. Since every vertex of $R$ has degree three in $\widehat{F}-M_0$, there are no edges within $R$. Consequently, $\widehat{F}-M_0$ is obtained by subdividing every edge of $K_4$ once. Now, consecutive vertices $u_i,u_{i+1}$ have no common neighbor in $R$. Indeed, a common neighbor $r$ would give the $5$-cycle $v_iu_iru_{i+1}v_{i+1}$ in $\widehat{G}$. Consequently, $N(u_i)\cap R$ is disjoint from both $N(u_{i-1})\cap R$ and $N(u_{i+1})\cap R$. Since a two-element subset of a four-element set has a unique disjoint two-element subset, we obtain $N(u_{i-1})\cap R=N(u_{i+1})\cap R$, contradicting the fact that the six pairs of neighbors are distinct.

Therefore, $\widehat{F}=\Cube$. By the inequality above, every $4$-cycle of $\widehat{F}$ contains an edge of $M_0$. The cube has six $4$-cycles, and each contains an edge of $M_0$. Since each edge belongs to exactly two $4$-cycles and $|M_0|=3$, all three edges of $M_0$ must belong to $\widehat{F}$, and each $4$-cycle contains exactly one of them. In particular, all six vertices $u_i$ belong to $\widehat{F}$. Since $\widehat{F}$ is cubic, it is a component of $\widehat{H_0}$. Any other component of $\widehat{H_0}$ contains none of the $u_i$ and hence has no edge to $\widehat{C}$ in $\widehat{G}$. This contradicts the connectivity of $\widehat{G}$. Therefore, $\widehat{H_0}=\widehat{F}$. Let $\widehat{O}=\widehat{F}-M_0$. Since $\widehat{F}$ is the cube and $M_0$ is a matching of size three, $\widehat{O}$ is connected. Let $\{x,y\}=V(\widehat{F})\setminus\{u_0,\ldots,u_5\}$.

Since $\widehat{O}$ is connected and only $x,y$ have degree three, every maximal path whose internal vertices have degree two has both ends in $\{x,y\}$. Replacing each such path by a single edge (allowing loops and parallel edges), we obtain a connected multigraph on $x,y$, with both vertices of degree three. Hence, it consists either of three parallel $x$--$y$ edges or of one $x$--$y$ edge and a loop at each of $x,y$. Consequently, $\widehat{O}$ consists either of three internally disjoint $x$--$y$ paths or of two vertex-disjoint cycles joined by a path. Note that $\widehat{O}$ is a subgraph of $\widehat{G}$. The latter is impossible, since both cycles have length at least six, whereas $\widehat{O}$ has only eight vertices. Thus, $\widehat{O}$ consists of three internally disjoint $x$--$y$ paths. Since $\widehat{O}$ has nine edges, the lengths of these paths sum to nine. Moreover, the union of any two paths is a cycle of length at least six. It follows that each path has length three. We may therefore write $\widehat{O}=xa_1c_1y\cup xa_2c_2y\cup xa_3c_3y$.

For each $i\in\Z_6$, the vertices $u_i,u_{i+1}$ have distance at least three in $\widehat{O}$. Otherwise, a path of length at most two between them, together with the edges $u_iv_i$, $u_{i+1}v_{i+1}$, and $v_iv_{i+1}$, would give a cycle of length at most five in $\widehat{G}$.

Recall that $\widehat{O}$ consists of the three paths $xa_1c_1y$, $xa_2c_2y$, and $xa_3c_3y$. In $\widehat{O}$, the distance between $a_i$ and $c_i$ is $1$, while any two distinct vertices among $a_1,a_2,a_3$ or among $c_1,c_2,c_3$ are at distance $2$. Moreover, the distance between $a_i$ and $c_j$ is $3$ whenever $i\ne j$. Since each edge of $M_0$ joins two vertices at distance at least three in $\widehat{O}$, every edge of $M_0$ must be of the form $a_ic_j$ with $i\ne j$. As $M_0$ is a perfect matching on these six vertices, there are only two possibilities: $\{a_1c_2,a_2c_3,a_3c_1\}$ and $\{a_1c_3,a_2c_1,a_3c_2\}$. After relabeling the three paths, we may assume that $M_0=\{a_1c_2,a_2c_3,a_3c_1\}$. Let $M_1=\{a_1c_3,a_2c_1,a_3c_2\}$. By the preceding distance observation, $u_iu_{i+1}\in M_0\cup M_1$ for every $i\in\Z_6$. Since these six pairs are distinct and $M_0=\{u_0u_1,u_2u_3,u_4u_5\}$, we have $M_1=\{u_1u_2,u_3u_4,u_5u_0\}$.

The permutation that interchanges $a_2,a_3$ and $c_2,c_3$ preserves $\widehat{O}$ and maps $M_0$ to $M_1$. Hence, $\widehat{O}+M_1$ is also isomorphic to the cube. Let $\widehat{H_1}$ be obtained from $\widehat{O}$ by adding $M_1$, with signs chosen so that $\dist(b_1,b_2),\dist(b_3,b_4),\dist(b_5,b_0)\ge2$. Thus, \Cref{lem:sixlist} applies after cyclically relabeling $\widehat{C}$. If $\widehat{H_1}$ is circular $3$-colorable, its coloring extends to $\widehat{G}$, a contradiction. Thus, $\widehat{H_1}$ is not circular $3$-colorable and thus is switching isomorphic to $\Cube$. The same holds for $\widehat{H_0}$. Consequently, all $4$-cycles in both graphs are negative.

Switch at the six vertices $u_i$ so that all edges
$v_iu_i$ are negative. By our choice of signs, all edges
in $M_0\cup M_1$ are then positive. For each $i\ne j$,
the edge $a_ic_j$ belongs to one of the two matchings.
The two $4$-cycles containing this edge are
$xa_ic_ja_j$ and $yc_ia_ic_j$. Since both are negative,
we obtain
$\sigma(xa_i)\sigma(xa_j)\sigma(a_jc_j)=-1$ and
$\sigma(a_ic_i)\sigma(c_iy)\sigma(c_jy)=-1$.
These equations imply that all $\sigma(xa_i)$ are equal,
all $\sigma(a_ic_i)=-1$, and all $\sigma(c_iy)$ are equal.

We may further switch at $x$ and $y$ so that all edges
$xa_i$ and $c_iy$ are positive. This does not affect
the signs of $v_iu_i$, the edges in $M_0\cup M_1$,
or the edges $a_ic_i$. Thus, each path $xa_ic_iy$
has signs $+,-,+$.

Finally, set $\phi(x)=\phi(y)=2$ and
$\phi(a_i)=\phi(c_i)=0$ for $i=1,2,3$, and color $C$
alternately with $1$ and $5$. Since the paths
$xa_ic_iy$ have signs $+,-,+$ and all edges $v_iu_i$
are negative, this gives a circular $3$-coloring of
$\widehat{G}$, a contradiction.
\end{proof}

\subsection{Excluding all negative cycles}\label{sec:negative}
We now show that $\widehat{G}$ contains no negative cycle.

Suppose to the contrary that $\widehat{G}$ contains a negative cycle, and let $\widehat{C}=v_0v_1\cdots v_{k-1}v_0$ be the shortest one. Note that $\widehat{C}$ is an induced cycle, as any chord would imply a shorter negative cycle. Let $u_i$ be the neighbor of $v_i$ outside $\widehat{C}$. All subscripts are taken modulo $k$.

We first show that the vertices $u_i$ are distinct and independent. If $u_i=u_j$ for some distinct $i,j$, then the two $v_i$--$v_j$ paths of $\widehat{C}$ both have length at least four, since $\widehat{G}$ is of girth at least six. Together with the path $v_i u_i v_j$, they give two shorter cycles of opposite signs, a contradiction. If $u_i u_j$ is an edge, both paths have length at least three. If both have length greater than three, the same argument again gives a shorter negative cycle. Otherwise, a path of length three and the path $v_i u_i u_j v_j$ form a six-cycle. When $k>6$, this six-cycle is positive by the choice of $C$. When $k=6$, the two six-cycles obtained from the two paths have opposite signs, so one is positive. Both possibilities contradict \Cref{prop:positive6}.

Let $p_i,q_i$ be the other neighbors of $u_i$. Since the vertices $u_i$ are pairwise distinct and independent and $\widehat C$ is induced, all $p_i,q_i$ lie outside $V(\widehat{C})\cup\{u_0,\ldots,u_{k-1}\}$. Delete $V(\widehat{C})\cup\{u_0,\ldots,u_{k-1}\}$ and replace each path $p_i u_i q_i$ by a virtual edge $e_i=p_iq_i$ of sign $-\sigma(p_i u_i)\sigma(u_iq_i)$. Denote the resulting graph by $\widehat{H}$ and put $E=\{e_0,\ldots,e_{k-1}\}$. The graph $\widehat{H}$ is cubic. It is simple: the ends of each virtual edge are distinct, an old edge with the same ends would give a triangle in $\widehat{G}$, and two virtual edges with the same ends would give a $4$-cycle.

For a cycle $B$ in $\widehat{H}$, let $\widetilde B$ be the cycle in $\widehat{G}$ obtained by replacing each virtual edge of $B$ with its corresponding two-edge path. Then
\begin{equation}\label{eq:lift}
    |\widetilde B|=|B|+|E(B)\cap E|,\qquad
    \sigma(\widetilde B)=(-1)^{|E(B)\cap E|}\sigma(B).
\end{equation}
Also, $e_i$ and $e_{i+1}$ have no common endpoint, since otherwise a common endpoint $r$ would give the five-cycle $v_i u_i r u_{i+1}v_{i+1}$ in $\widehat{G}$.

\begin{lemma}\label[lemma]{lem:badcomponents}
Every noncolorable component of $\widehat{H}$ is switching isomorphic to $\Cube$ or $\Pet$.
\end{lemma}

\begin{proof}
Let $\widehat{J}$ be a noncolorable component. By \Cref{lem:minimal}, $\widehat{J}$ contains a subgraph $\widehat{F}$ that is switching isomorphic to a member of $\F$. If $\widehat{F}$ contains a triangle, then~\eqref{eq:lift} and the girth of $\widehat{G}$ imply that all three edges of this triangle are virtual. A negative triangle would give a positive six-cycle in $\widehat{G}$, which is impossible. A positive triangle gives a negative six-cycle, so the choice of $\widehat{C}$ forces $k=6$. Thus, if $\widehat{F}$ contains a triangle, all its triangles are positive and $|E|=6$.

The graph $\Prism$ has a negative triangle, while the triangles of $\Dia$ contain ten distinct edges. Hence, neither can be $\widehat{F}$. The two triangles of $\Gthree$ require six virtual edges. However, by the vertex labeling in~\Cref{fig:forbidden}, its four-cycle $c_8c_1c_3c_4$ contains only one of these six edges, so it requires another virtual edge by~\eqref{eq:lift}. Thus, $\Gthree$ is also excluded.

Suppose that $\widehat{F}$ is $K_4^+$ or $\Kfourstar$. Consider two triangles sharing an edge $h$. Their five edges must all be virtual, and $h$ is adjacent with the other four. Since $|E|=6$, at most one virtual edge is disjoint from $h$. On the other hand, the two edges immediately preceding and following $h$ in the cyclic order $e_0,\ldots,e_5$ are distinct and must both be disjoint from $h$. This is a contradiction.

Therefore, $\widehat{F}$ is $\Cube$ or $\Pet$. Since both graphs are cubic, we have $\widehat{J}=\widehat{F}$.
\end{proof}

Now we are ready to prove \Cref{thm:obstructions}.

\begin{proof}[Proof of~\Cref*{thm:obstructions}]
Suppose first that $\widehat{H}$ is colorable. By \Cref{lem:local}, each vertex of $\widehat{C}$ has a consecutive list of at least four available colors. Restricting these lists to four consecutive colors and applying \Cref{lem:four}, we obtain a coloring of $\widehat{C}$. We can then color each $u_i$ independently, since the vertices $u_i$ are independent. This gives a coloring of $\widehat{G}$.

Now suppose that $\widehat{H}$ is not colorable. By \Cref{lem:badcomponents}, every noncolorable component of $\widehat{H}$ is switching isomorphic to $\Cube$ or $\Pet$. Fix one such component $\widehat{J_0}$.

Suppose first that $\widehat{J_0}=\Cube$. By~\eqref{eq:lift}, every $4$-cycle of $\widehat{J_0}$ contains at least two virtual edges. Since the cube has six $4$-cycles and each edge belongs to exactly two of them, we obtain $|E\cap E(\widehat{J_0})|\ge6$. Since the cube has no matching of size greater than four, the at least six virtual edges cannot be pairwise disjoint. Thus, two of them, say $e=e_i$ and $f=e_j$, share an endpoint. Since consecutive virtual edges have no common endpoint, $v_i$ and $v_j$ are nonadjacent in $\widehat{C}$.

Now suppose that $\widehat{J_0}=\Pet$. By~\eqref{eq:lift}, every $5$-cycle of $\widehat{J_0}$ contains a virtual edge. Since the Petersen graph has twelve $5$-cycles and each edge belongs to four of them, we have $|E\cap E(\widehat{J_0})|\ge3$. As $k\ge6$, among the corresponding vertices of $\widehat{C}$ there are two nonadjacent vertices, say $w,z$. Let $e,f$ be their corresponding virtual edges.

In either case, we have obtained two virtual edges $e,f$ whose corresponding vertices $w,z$ on $\widehat{C}$ are nonadjacent. Moreover, $e,f$ are adjacent if $\widehat{J_0}=\Cube$, and are distinct if $\widehat{J_0}=\Pet$. By \Cref{lem:pairrepair}, $\widehat{J_0}-e$ has a coloring that weakly violates $e$ and strongly satisfies $f$.

Every component of $\widehat{H}$ contains a virtual edge, since otherwise it would already be a component of $\widehat{G}$, contrary to the connectivity of $\widehat{G}$. For each other noncolorable component $\widehat{J}$, choose a virtual edge $e_J\in E(\widehat{J})\cap E$. By \Cref{lem:deletee}, $\widehat{J}-e_J$ admits a circular $3$-coloring that weakly violates $e_J$. We also color every colorable component of $\widehat{H}$.

For each $i$, let $L(v_i)$ consist of the colors that can be assigned to $v_i$ while allowing a color at $u_i$ compatible with its two already colored neighbors $p_i,q_i$. By \Cref{lem:local}, these lists are consecutive. The coloring of $\widehat{J_0}-e$ gives $|L(w)|=3$ and $|L(z)|=5$, with all other lists arising from $\widehat{J_0}$ having size at least four. Each other noncolorable component gives exactly one list of size three, while all remaining lists have size at least four.

The components of $\widehat{H}$ partition $V(\widehat{C})$ according to their corresponding virtual edges. Switch at vertices of $\widehat{C}$ so that its only negative edge is incident with $w$. Translating all colors in a component of $H$ by three translates precisely the lists corresponding to its virtual edges by three. We may therefore translate the lists corresponding to $\widehat{J_0}$ so that $L(z)$ contains all three even colors. Independently, for each other noncolorable component, we translate its lists so that its unique list of size three contains two even colors. Thus, every list except possibly $L(w)$ contains at least two even colors.

If $L(w)$ contains only one even color, switch at $w$, which translates $L(w)$ by three and moves the unique negative edge to the other edge incident with $w$. Since $w,z$ are nonadjacent, this edge is not incident with $z$. Now every list contains at least two even colors, and $L(z)$ contains all three. By \Cref{lem:compensation}, $\widehat{C}$ has an $L$-coloring.

For each $i$, we can then choose a color for $u_i$ compatible with its three neighbors. These choices are independent, since the vertices $u_i$ are independent. Hence, we obtain a coloring of $\widehat{G}$, a contradiction.

It follows that $\widehat{G}$ has no negative cycle. Switch its signature so that all edges are positive. Since $\widehat{G}$ is connected and cubic, it is neither $K_4$ nor an odd cycle. Thus, Brooks' theorem ~\cite{Brooks1941} gives a proper three-coloring of $\widehat{G}$. Replacing its colors by $0,2,4$ and undoing the switching gives a circular $3$-coloring of $\widehat{G}$, the final contradiction.

This proves the sufficient direction of \Cref{thm:obstructions}. The necessary direction follows from \Cref{lem:data} and \Cref{lem:k4star}. This completes the proof of \Cref{thm:obstructions}.
\end{proof}

\section{Concluding remarks}
We first prove the last corollary.

\begin{proof}[Proof of~\Cref*{cor:main2}]
We first show that every graph in $\F$ is $3$-critical. By~\Cref{lem:data} and \Cref{lem:k4star}, none of these graphs admits a circular $3$-coloring.

For each $\widehat{H}\in\F\setminus\{K_4^+\}$ and each
edge $e\in E(\widehat{H})$, \Cref{lem:deletee}
provides a circular $3$-coloring of $\widehat{H}-e$.
Thus, deleting any edge leaves a circular $3$-colorable
graph. Moreover, for any vertex $v\in V(\widehat{H})$,
we may choose an edge $e$ incident with $v$ and restrict
the coloring of $\widehat{H}-e$ to $\widehat{H}-v$.
Hence, deleting any vertex also leaves a circular
$3$-colorable graph.

It remains to consider $K_4^+$. Since all its edges are
positive, deleting any vertex leaves a positive triangle,
which is circular $3$-colorable. For any edge $e=xy$,
let $z,w$ be the other two vertices. The assignment
$\varphi(x)=\varphi(y)=0$, $\varphi(z)=2$, and
$\varphi(w)=4$ is a circular $3$-coloring of $K_4^+-e$.
Thus, $K_4^+$ is also $3$-critical.

Conversely, let $\widehat{G}$ be a $3$-critical signed subcubic graph. Since $\widehat{G}$ is not circular $3$-colorable, \Cref{thm:obstructions} implies that it contains a subgraph switching isomorphic to some $\widehat{F}\in\F$. Since $\widehat{F}$ is not circular $3$-colorable, this subgraph cannot be proper, by the criticality of $\widehat{G}$. Therefore, $\widehat{G}$ is switching isomorphic to a member of $\F$.

Consequently, the seven graphs in $\F$ are precisely the $3$-critical signed graphs with maximum degree three, up to switching isomorphism.
\end{proof}

For any even $\Delta$, by the signed version of Brooks' theorem in~\cite{MRS2016}, every connected signed graph $\widehat{G}$ with maximum degree $\Delta$ admits a circular $(\Delta,1)$-coloring unless it is switching isomorphic to an all-positive complete graph, a positive odd cycle, or a negative even cycle. In particular, when $\Delta\geq 4$, the only exception is a signed graph switching isomorphic to an all-positive complete graph. However, the case of odd $\Delta$ remains open. For any positive integer $k$, a signed graph is \emph{$k$-critical} if it admits no circular $k$-coloring, but deleting any edge or vertex results in a signed graph that is circular $k$-colorable. We pose the following problem.

\begin{problem}
For every odd integer $\Delta>3$, are there only finitely (up to switching isomorphism) many signed graphs with maximum degree $\Delta$ that are $\Delta$-critical?
\end{problem}

\section*{Acknowledgments}
Zhouningxin Wang is supported by National Natural Science Foundation of China (No. 12301444) and the Fundamental Research Funds for the Central Universities, Nankai University.

\section*{Declaration of Generative AI Use}
The main ideas of this work are original and were developed independently by the authors. In particular, the authors discovered all seven exceptional graphs entirely by hand, without AI assistance. During the preparation of the manuscript, the authors used ChatGPT 6 to simplify the proof that excludes 4-cycles, 5-cycles, and 6-cycles. All AI-assisted arguments were carefully reviewed, revised, and independently verified by the authors. The authors take full responsibility for the mathematical correctness of the results, the final formulation of the proofs, and the entire content of the manuscript.

\appendix
\section{Signed graphs on at most $10$ vertices}\label[appendix]{app:small}

In this appendix we verify~\Cref{lem:data} and \Cref{lem:deletee} using two computer programs. The first program enumerates the $2$-connected cubic graphs on at most $10$ vertices and tests all signatures up to switching. The second verifies that, for every $\widehat{F}\in\F\setminus\{K_4^+\}$ and every edge $e=xy\in E(\widehat{F})$, the graph $\widehat{F}-e$ admits a circular $3$-coloring $\varphi$ such that, viewed as an assignment on $V(\widehat{F})$, $\varphi$ weakly violates $e$.

The enumeration results are summarized below. The column ``Graphs'' gives the number of isomorphism types of underlying $2$-connected cubic graphs, and the column ``Signatures'' gives the number of signatures tested after switching each fixed spanning tree to be positive. The column ``Noncolorable'' gives the number of noncolorable signatures, while the last column lists their switching-isomorphism types.

\begin{center}
\begin{tabular}{c r r r l}
\toprule
$n$ & Graphs & Signatures & Noncolorable & Types\\
\midrule
4  & 1  & 8    & 1 & $K_4^+$\\
6  & 2  & 32   & 2 & $\Prism$\\
8  & 5  & 160  & 3 & $\Dia,\Gthree,\Cube$\\
10 & 18 & 1152 & 2 & $\Pet$\\
\midrule
Total & 26 & 1352 & 8 & Six cubic classes\\
\bottomrule
\end{tabular}
\end{center}

The enumeration shows that the six graphs in $\Fc$ are precisely the noncolorable $2$-connected cubic signed graphs on at most ten vertices, up to switching isomorphism. The second program verifies all $67$ weak-violation colorings, one for each edge of every graph in $\F\setminus\{K_4^+\}$.

The Python source files are available at \href{https://github.com/xing020202/color}{the GitHub repository}.

\end{document}